\documentclass[11pt,a4paper]{article}
\usepackage{fontspec}
\usepackage{amsmath,amssymb,amsthm,mathtools}
\usepackage[a4paper,margin=25mm,headheight=15pt]{geometry}
\usepackage{booktabs,longtable,array,enumitem,fancyhdr,xcolor,needspace}
\usepackage[hidelinks,unicode]{hyperref}
\hypersetup{pdftitle={Unipotent Brauer groups of abelian varieties: the supersingular staircase and low-dimensional classifications},pdfauthor={Yuan Yang}}
\setlist{itemsep=2pt,topsep=3pt}
\renewcommand{\arraystretch}{1.15}
\newcommand{\W}{\mathbf W}
\newcommand{\U}{\mathbf U}
\newcommand{\A}{\mathcal A}
\newcommand{\R}{\mathcal R}
\newcommand{\D}{\mathcal D}
\newcommand{\cris}{\mathrm{cris}}
\newcommand{\Br}{\operatorname{Br}}
\newcommand{\diag}{\operatorname{diag}}
\newcommand{\coker}{\operatorname{coker}}
\newcommand{\GL}{\operatorname{GL}}
\newcommand{\rk}{\operatorname{rk}}
\newcommand{\corank}{\operatorname{corank}}

\newcommand{\vp}{v_p}
\newcommand{\vq}{v_q}
\newcommand{\vv}{v_p}
\newcommand{\barS}{\overline{S}}
\newcommand{\im}{\operatorname{im}}
\newcommand{\Span}{\operatorname{span}}

\newcommand{\eps}{\varepsilon}
\newcommand{\word}[1]{\mathtt{#1}}

\theoremstyle{plain}
\newtheorem{theorem}{Theorem}[section]
\newtheorem{lemma}[theorem]{Lemma}
\newtheorem{proposition}[theorem]{Proposition}

\theoremstyle{definition}

\theoremstyle{remark}

\title{Unipotent Brauer groups of abelian varieties:\\the supersingular staircase\\and low-dimensional classifications}
\author{Yuan Yang}
\date{}
\begin{document}
\maketitle
\begin{abstract}
Let $A$ be an abelian variety over an algebraically closed field of characteristic $p>0$, and let $\U_A$ be the connected unipotent quasi-algebraic group attached to its Brauer group. We determine the Witt-vector isogeny type of $\U_A$ when $A$ is supersingular of $a$-number one: in dimension $g$ it is the product of the perfected truncated Witt groups of lengths $1,2,\ldots,g-1$, a staircase that rises one step at a time and omits none. The proof computes the Smith exponents of a noncommutative crystalline pencil by means of a weighted Schur complement and short inverse-Frobenius paths, and it is uniform in the Witt coefficients of the Dieudonn\'e module. We then classify the possible isogeny types of $\U_A$ in dimensions four and five: there are eleven and thirty types, respectively, and each is realized in every positive characteristic. Exhaustion draws on Newton polygons, a complete circular-word enumeration of the relevant BT$_1$ modules, semilinear Bockstein calculations, and superspecial-envelope bounds. The arguments include characteristic two, and none of them requires a principal polarization.
\end{abstract}

\section{Introduction}\label{sec:introduction}
In positive characteristic, the Brauer group of an abelian variety knows more than its divisible torsion can tell. Beside the divisible part sits a bounded unipotent piece with a natural quasi-algebraic structure, and up to isogeny this group is a product of truncated Witt groups. The crystalline description of Grammatica--Skorobogatov--Yang~\cite{GSY} makes this structure accessible as the cokernel of a semilinear map between integral lattices. Such a product is recorded by a partition, the list of its Witt lengths. Two coarse features of that partition lie within reach of familiar invariants: its size is governed by the Newton polygon, and its number of parts by the $p$-torsion $A[p]$. The question pursued here is finer and, to us, more intriguing: which individual lengths occur? It is a question about the shape of a partition rather than its size.

Throughout, $k$ is algebraically closed of characteristic $p>0$, $W=W(k)$, and $\sigma$ is the Witt Frobenius. For an abelian variety $A/k$ of dimension $g$, put
\[
 M=H^1_{\cris}(A/W),\qquad a(A)=\dim_k M/(FM+VM),\qquad f(A)=\text{$p$-rank of }A.
\]
Here $M$ is the contravariant Dieudonn\'e module of $A[p^\infty]$, and we use the convention $FV=VF=p$, with $F$ and $V$ respectively $\sigma$- and $\sigma^{-1}$-semilinear. The group $\U_A$ is the connected perfect, equivalently quasi-algebraic, group of~\cite[Definition 1.8]{GSY}. Its $k$-points identify with $H^3(A,\mathbf Z_p(1))[p^\infty]$, where
$H^i(A,\mathbf Z_p(1))=\varprojlim_n H^i_{\mathrm{fppf}}(A,\mu_{p^n})$, and its crystalline realization is the cokernel recalled below. Write $\W_n$ for the perfection of the group of $p$-typical Witt vectors of length $n$, and let $\sim$ denote isogeny equivalence, that is, equivalence modulo finite groups. We encode a Witt isogeny type by a partition:
\[
 [n_1,\ldots,n_r]\quad\Longleftrightarrow\quad
 \U_A\sim\prod_{i=1}^r\W_{n_i},\qquad 1\le n_1\le\cdots\le n_r.
\]
The empty partition $[]$ stands for the zero group, and a superscript indicates repetition. Three numerical shadows of the partition will recur throughout:
\[
 D=\dim\U_A=\sum_i n_i,\qquad
 r=\dim\U_A[p]=\#\{n_i\},\qquad e=\max_i n_i,
\]
with $e=0$ for the zero group.

\begin{theorem}[Staircase theorem]\label{thm:staircase}
Let $A/k$ be supersingular of dimension $g\ge1$ and $a(A)=1$. Then
\begin{equation}\label{eq:staircase}
 \U_A\sim\prod_{i=1}^{g-1}\W_i.
\end{equation}
The statement holds in every positive characteristic and for arbitrary Witt coefficients, and it requires no principal polarization. For $g=1$ the product is empty.
\end{theorem}

The staircase formula was conjectured by Yang~\cite[Conjecture 5.2.1]{Yang}, and the pure cyclic example was established in~\cite[Proposition 5.2.2]{Yang}. Zhang~\cite[Theorem 5.13]{Zhang} also treats the cyclic family $F^g-V^g$, together with finer domino and Brauer-group structures. Theorem~\ref{thm:staircase} allows arbitrary cyclic parameters, subject only to the supersingular Newton condition. What makes the formula striking is its rigidity. The parameters range over Witt vectors constrained only by valuation bounds, and at special values individual terms of the pencil cancel; yet every length from $1$ to $g-1$ survives, and each occurs exactly once.

The proof, given in Section~\ref{sec:staircase}, takes place over a noncommutative discrete valuation ring and proceeds in three movements. First, after adjoining $q$ with $q^2=p$, triangular weights make $F/q$ integral and invertible. Second, a complementary block of units compresses the exterior-square pencil, a matrix of size $g(2g-1)$, to a $(g-1)\times(g-1)$ matrix with entries $q^{i+j}S_{ij}$. Third, reduction modulo $q$, followed by the formal expansion of the inverse at $z=\infty$, forces every leading principal block of $S$ to be invertible. The weights $q^{i+j}$ then turn into the steps of the staircase: the positive Smith exponents are exactly $1,2,\ldots,g-1$. Because the argument controls each pivot separately, it yields every intermediate length, including at parameter values where other terms cancel.

\begin{theorem}[Fourfold and fivefold classification]\label{thm:classification}
For every prime $p$, the possible Witt isogeny types of $\U_A$ for abelian fourfolds over $k$ are exactly the following eleven partitions:
\begin{gather*}
 [],\ [1],\ [1^2],\ [1^3],\ [1,2],\ [1^4],\ [1^2,2],\\
 [1^6],\ [1^4,2],\ [1^2,2^2],\ [1,2,3].
\end{gather*}
For abelian fivefolds, the possibilities are exactly these eleven partitions together with the following nineteen:
\begin{gather*}
 [1^3,2],\ [1^5],\\
 [1^2,2,3],\ [1^3,2^2],\ [1^5,2],\ [1^7],\\
 [1,2^2,3],\ [1^2,2^3],\ [1^4,2^2],\ [1^6,2],\ [1^8],\\
 [1,2,3,4],\ [1,2^3,3],\ [1^2,2,3^2],\ [1^3,2^2,3],\\
 [1^4,2^3],\ [1^6,2^2],\ [1^8,2],\ [1^{10}].
\end{gather*}
Every listed type is realized in every characteristic $p>0$.
\end{theorem}

We stress that these are classifications of the groups $\U_A$ up to isogeny, not of the abelian varieties $A$ up to isogeny. Indeed, $D$ is determined by the Newton polygon, whereas the partition can vary within a single isogeny class of abelian varieties: the isogeny class fixes the size of the partition, but not its shape. Outside the supersingular case, the full Brauer group also has divisible summands, governed by crystalline slope multiplicities and the Picard number. We make no assertion about principal polarizations or Jacobian realizations.

The proof of Theorem~\ref{thm:classification} has two distinct halves. Exhaustion uses the Newton dimension formula, the BT$_1$ invariant $r$, first Bocksteins, and superspecial-envelope estimates; each of these removes some candidate partitions, and together they leave exactly the listed ones. Existence is proved separately, by explicit integral Dieudonn\'e lattices and their realization on isogenous abelian varieties. Products require care because of their mixed tensor terms: in general,
\[
 \U_{A\times B}\sim\U_A\times\U_B\times\U_{M_A\otimes M_B},
\]
so partitions cannot simply be concatenated.

From the literature we draw the crystalline cokernel and dimension formulas~\cite{GSY}, cyclic Dieudonn\'e presentations~\cite{LNV}, localization in the isogeny category~\cite{Brion}, and the rigidity of minimal groups together with the realization of Newton polygons~\cite{Oort,OortNP}. The weighted matrix argument and the detailed classification deductions are given here in full. Computational certificates record finite combinatorial identities, but the assertions that are uniform in $p$ and in the Witt coefficients rest on the proofs below, not on computation.

\paragraph{What the classification reveals.}
In dimension four, the Newton polygon and $A[p]$ together determine the partition (Section~\ref{sec:fourfold-proof}). In dimension five they very nearly do. The Newton polygon and $r$ determine the partition in every case but one, the supersingular case $r=5$; there the first Bockstein, which reads the Nygaard pencil one $p$-adic digit deeper than $r$ does, tells the two candidates apart (Section~\ref{sec:realization}). We return to this observation at the end of the paper.

\paragraph{Organization.}
Section~\ref{sec:staircase} proves Theorem~\ref{thm:staircase}. Section~\ref{sec:classification-invariants} assembles the crystalline invariants used in the classification: the general Nygaard pencil, the dimension formula, and the first Bockstein. Section~\ref{sec:bt1} computes the number $r$ of Witt factors from circular words and enumerates all local-local BT$_1$ types in dimensions four and five, and Section~\ref{sec:envelopes} derives exponent bounds from superspecial envelopes. With these tools in hand, Section~\ref{sec:fourfold-proof} completes the exhaustion in dimension four. Sections~\ref{sec:fivefold-cyclic}--\ref{sec:ss-envelopes} work through the fivefold cases, organized by Newton stratum and by the rank $r$, and Section~\ref{sec:realization} completes the exhaustion in dimension five and realizes all thirty types. The appendices describe the enumeration algorithm and the data needed to reproduce the finite computations.

\section{The staircase theorem}\label{sec:staircase}
This section contains the complete weighted Schur complement argument. In outline, a pencil of size $g(2g-1)$ is compressed to a matrix of size $g-1$, whose pivots are then read off one at a time; each pivot contributes one step of the staircase. The matrix calculation is valid for arbitrary Witt coefficients and every prime: no step divides by $2$, and no Witt coefficient is ever moved past Frobenius as though the two commuted. Throughout the proof, $A$ is supersingular, $a(A)=1$, and $g\ge2$; the case $g=1$ is treated at the end, in Subsection~\ref{sc:sec:9}.

\subsection{Cyclic normal form and the necessary Newton bounds}\label{sc:sec:1}
Put $W=W(k)$ and $K=W[1/p]$; let $\sigma$ be the Witt Frobenius, and normalize $\vp(p)=1$. The operator $F$ is $\sigma$-semilinear, $V$ is $\sigma^{-1}$-semilinear, and $FV=VF=p$.

\paragraph{The cyclic relation.}
Since $M$ is bi-nilpotent and $a(M)=1$, we may choose a cyclic generator $v$. By Lemmas 5.7--5.8 of Lau--Nicole--Vasiu~\cite{LNV}, it satisfies a relation
\[
 F^gv+\sum_{i=1}^{g-1}a_iF^iv+cv
       +\sum_{i=1}^{g-1}b_iV^iv+uV^gv=0,
 \qquad u\in W^\times,
\]
with all coefficients written to the left of the operators. The noncommutative Newton polygon of this relation is the Newton polygon of $M$. Write $V^i=p^iF^{-i}$ and assign the horizontal coordinate $-s$ to the term in $F^s$; the endpoints are then $(-g,0)$ and $(g,g)$. Since the polygon is the single segment of slope $1/2$ joining them,
\begin{equation}\label{sc:eq:bounds}
 \vp(a_i),\vp(b_i)\geq\left\lceil\frac{g-i}{2}\right\rceil,
 \qquad \vp(c)\geq\left\lceil\frac g2\right\rceil.
\end{equation}
Indeed, the height of the term in $F^i$ must be at least $(g-i)/2$, while that of the term in $V^i$ is $i+\vp(b_i)$ and must be at least $(g+i)/2$. Only the noncommutative polygon enters here; no characteristic polynomial of an ordinary matrix is used.

\paragraph{Simultaneous normalization of both endpoints.}
Replace $v$ by $v'=tv$ with $t\in W^\times$, keeping the coefficient of $F^g$ equal to $1$. The coefficient at the other endpoint becomes
\[
 u'=u\frac{\sigma^g(t)}{\sigma^{-g}(t)}.
\]
To achieve $u'=1$ it suffices to solve $\sigma^{2g}(t)/t=\sigma^g(u^{-1})$. Modulo $p$, this is a multiplicative equation with nonzero right-hand side over an algebraically closed field, and so it has a solution. To pass from a solution modulo $p^n$ to one modulo $p^{n+1}$, replace $t$ by $t(1+p^nz)$; this requires only solving $x^{p^{2g}}-x=d$, which is again possible over $k$. Hence a solution exists in $W^\times$. The remaining coefficients are merely multiplied by ratios of units, so the bounds \eqref{sc:eq:bounds} persist. From now on we take $u=1$.

\paragraph{A fixed basis and matrix conventions.}
We work in the basis
\begin{equation}\label{sc:eq:basis}
 e_j=F^jv\ (0\leq j<g),\qquad
 e_{2g-i}=-V^iv\ (1\leq i\leq g).
\end{equation}
The basis used in~\cite{LNV} contains $F^gv$ rather than $V^gv$; exchanging this one vector by means of the relation, whose endpoint coefficients are units, shows that \eqref{sc:eq:basis} is again a $W$-basis. Write $F=G\sigma$. Then
\begin{equation}\label{sc:eq:G}
\begin{aligned}
 Ge_j&=e_{j+1} &&(0\leq j<g-1),\\
 Ge_{g-1}&=e_g-\sum_{i=1}^{g-1}a_ie_i-ce_0
                    +\sum_{i=1}^{g-1}b_ie_{2g-i},\\
 Ge_j&=pe_{j+1} &&(g\leq j<2g-1),\qquad
 Ge_{2g-1}=-pe_0.
\end{aligned}
\end{equation}
Here $G$ is the coefficient matrix, while $F$ itself remains semilinear. All parameters are confined to column $g-1$: this single column carries the whole family.

\subsection{The noncommutative valuation ring and Smith reduction}\label{sc:sec:2}
Let
\[
 L_0=W[z,z^{-1};\sigma],\qquad za=\sigma(a)z,
 \qquad \D=\operatorname{Frac}\bigl(K[z,z^{-1};\sigma]\bigr).
\]
The skew polynomial ring admits Euclidean division on both sides and hence has an Ore division ring of fractions. For a nonzero Laurent polynomial, define the Gauss valuation
\[
 \nu\!\left(\sum_j a_jz^j\right)=\min_j\vp(a_j).
\]
This valuation is multiplicative: once the largest power of the central element $p$ has been removed from each factor, both reductions modulo $p$ are nonzero, and so is their product, because the skew Laurent ring $k[z,z^{-1};\sigma]$ is a domain. Thus $\nu$ extends to $\D$ and satisfies
\[
 \nu(ab^{-1})=\nu(a)-\nu(b).
\]
Put
\begin{equation}\label{sc:eq:ring}
 \R=\{x\in\D:\nu(x)\geq0\},\qquad
 \kappa=\R/p\R=k(z;\sigma).
\end{equation}
Then $\R$ is a left and right discrete valuation ring, with central uniformizer $p$. Every nonzero element is $p^m$ times a unit, and every nonzero left or right ideal is generated by a power of $p$.

One may also view $\R$ as the Ore localization of $L_0$ at its primitive elements, namely those $s$ with $\nu(s)=0$. Indeed, for $x=ab^{-1}$ with $\nu(x)\geq0$, scale $a,b$ simultaneously so that $b$ is primitive; then $a$ remains integral. The same localized Dieudonn\'e ring appears in \S3.1.5 of Brion~\cite{Brion}, with $F=z$ and $V=pz^{-1}$; since $F$ is invertible there, the $V$-valuation agrees with the $p$-valuation.

\paragraph{The Dieudonn\'e determinant and its valuation.}
Because $za=\sigma(a)z$, the division ring $\D$ is in general noncommutative, and the ordinary determinant, together with its multiplicativity, is unavailable. Its replacement is the Dieudonn\'e determinant, a homomorphism
\[
 \det:\GL_m(\D)\longrightarrow
 \D^\times/[\D^\times,\D^\times],
\]
where $[\D^\times,\D^\times]$ is the subgroup generated by the multiplicative commutators $aba^{-1}b^{-1}$. It is best understood through Gaussian elimination: adding a multiple of one row to another leaves it unchanged, exchanging two rows contributes a factor $-1$, and the determinant of $\diag(d_1,\ldots,d_m)$ is the class of $d_1\cdots d_m$ in the quotient. Passing to the abelianization is precisely what makes the result independent of the choices made during elimination. Over a commutative field it reduces to the ordinary determinant.

Only the valuation of this determinant will be used. Since
\[
 \nu(aba^{-1}b^{-1})=0,
\]
the valuation $\nu$ descends to the quotient group above and yields an integer
\[
 \delta(C)=\nu\bigl(\det(C)\bigr).
\]
If row additions and row exchanges reduce $C$ to $\diag(d_1,\ldots,d_m)$, then $\delta(C)=\sum_j\nu(d_j)$; the sign from row exchanges has valuation zero. Moreover,
\[
 \delta(C_1C_2)=\delta(C_1)+\delta(C_2).
\]
Thus $\delta$ is the noncommutative counterpart of the valuation of a determinant; for commuting coefficients it is literally $\nu(\det C)$. The notation $\delta_q$ used below has the same meaning, with $\nu$ replaced by the valuation $v_q$ normalized by $v_q(q)=1$.

\begin{lemma}\label{sc:lem:smith}
For every full-rank square matrix $C\in M_n(\R)$, there exist $P,Q\in\GL_n(\R)$ such that
\[
 PCQ=\diag(p^{e_1},\ldots,p^{e_n}),\qquad
 0\leq e_1\leq\cdots\leq e_n.
\]
These exponents are unique. If $\delta(C)$ denotes the valuation of the Dieudonn\'e determinant, then $\delta(C)=\sum e_i$; an integral square matrix $C$ is invertible if and only if $\delta(C)=0$.
\end{lemma}
\begin{proof}
Move a nonzero entry of minimal valuation to the upper left corner and multiply it by a suitable unit to make it equal to $p^e$. Every other entry in its row and column is then divisible by $p^e$ on either side. Eliminate these entries by integral elementary transformations and proceed by induction. Because $p$ is central, the process never requires commuting arbitrary units past one another. Uniqueness of the exponents follows from the $\kappa$-dimensions of the successive $p$-quotients of the cokernel. Since matrices act on column vectors, the free modules here are regarded as right $\R$-modules.
\end{proof}

From now on we use only ordered matrix products, Schur complements, and $\delta$; ordinary determinants and determinantal ideals of noncommutative matrices never appear.

\subsection{From the crystalline cokernel to finite-length Witt groups}\label{sc:sec:3}
Let
\[
 E=\bigwedge^2_WM=H^2_{\cris}(A/W),\qquad
 T=p^{-1}F_E.
\]
The Nygaard lattice is $E^1=\{x\in E:T(x)\in E\}$. In the basis $e_a\wedge e_b$, $0\leq a<b<2g$, set
\begin{equation}\label{sc:eq:J}
 J_{(a,b)}=p^{j(a,b)},\qquad
 j(a,b)=\begin{cases}1,&b<g,\\0,&b\geq g.\end{cases}
\end{equation}
By \eqref{sc:eq:G}, we have $G=U_0\diag(\underbrace{1,\ldots,1}_{g},\underbrace{p,\ldots,p}_{g})$ with $U_0\in\GL_{2g}(W)$, so $E^1=JE$. Using the columns of $J$ as a basis of the domain, we represent $T-1$ by the integral skew polynomial matrix
\begin{equation}\label{sc:eq:pencil}
 \A=\left(p^{-1}\bigwedge^2G\,z-I_{g(2g-1)}\right)J.
\end{equation}
Here $z$ acts as the Witt Frobenius; it cannot be moved past arbitrary Witt coefficients.

Proposition 1.5(ii) and Corollary 1.7 of Grammatica--Skorobogatov--Yang~\cite{GSY}, which hold for every $p>0$, give, in the sense of quasi-algebraic/pro-algebraic groups,
\begin{equation}\label{sc:eq:crystalline}
 \U_A=\coker(T-1:E^1\longrightarrow E).
\end{equation}

\paragraph{Truncate before localizing.}
In the supersingular case all isocrystal slopes of $T$ vanish, so there is a full lattice $\Lambda$ with $T\Lambda=\Lambda$. After scaling we may assume $\Lambda\subset E$, and then $\Lambda\subset E^1$ because $T\Lambda=\Lambda\subset E$. Over an algebraically closed field, $T-1$ maps $\Lambda$ onto itself: modulo $p$ this is Lang's equation for an invertible semilinear operator, and successive lifts modulo $p^m$ complete the argument. Consequently \eqref{sc:eq:crystalline} is also the finite-length cokernel
\[
 \coker\bigl(T-1:E^1/\Lambda\longrightarrow E/\Lambda\bigr).
\]
In particular, we may choose $N$ so large that $p^N\U_A=0$.
Since $T-1$ commutes with multiplication by $p^N$, it induces a map
\[
 \overline{T-1}_N:E^1/p^NE^1\longrightarrow E/p^NE,
 \qquad
 \coker(\overline{T-1}_N)\simeq\U_A/p^N\U_A=\U_A.
\]
In the domain and codomain bases chosen above, this map is represented by the matrix $\A$ modulo $p^N$.

\begin{lemma}\label{sc:lem:bridge}
If the positive $p$-Smith exponents of \eqref{sc:eq:pencil} are $e_1,\ldots,e_s$, then
\[
 \U_A\sim\prod_{i=1}^{s}\W_{e_i}.
\]
\end{lemma}
\begin{proof}
Fix a sufficiently large finite $N$. On each successive quotient of the $p$-adic filtration of $\W_N$, a primitive skew Laurent polynomial acts as a nonzero additive Frobenius Laurent polynomial (negative powers of Frobenius are legitimate after perfection), and over an algebraically closed field such an operator is surjective with finite kernel. Induction along the filtration shows that the operator on $\W_N$ itself is surjective with finite kernel. It therefore becomes an isomorphism in the quotient of the abelian category of commutative pro-quasi-algebraic groups, in the sense of Serre, by its Serre subcategory of finite groups. In this quotient, Ore localization permits arbitrary $\R$-row and column transformations. Finally, the cokernel of a Smith diagonal entry $p^e$ is $\W_e$ (take $N\geq e$), and that of a unit entry is zero.
\end{proof}
The finite truncation is essential. We do not claim that a primitive operator on the infinite Witt group is an isogeny with finite kernel; indeed, $\sigma-1$ on the infinite Witt group has an infinite pro-\'etale kernel.

\subsection{Half-integral weights and an integral invertible companion matrix}\label{sc:sec:4}
The weights we need are half-integral, so we adjoin a square root of $p$. Let $W_q=W[q]/(q^2-p)$ be the Eisenstein extension, and extend $\sigma$ by $\sigma(q)=q$. Then $W_q$ is a discrete valuation ring with uniformizer $q$ and residue field still equal to $k$; the construction works equally well when $p=2$. The same Gauss valuation construction gives $\R_q$, with
\[
 \R\subset\R_q,\qquad \vq(x)=2\nu(x)\ (x\in\D^\times),
 \qquad \R_q/q\R_q=\kappa.
\]
The element $q$ remains central in the skew division ring.

Define the triangular weights and the new basis by
\begin{equation}\label{sc:eq:weights}
 h_j=\min(j,2g-j),\qquad f_j=q^{-h_j}e_j
 \quad(0\leq j<2g).
\end{equation}
Write $\mathsf H=F/q$ for the semilinear operator in this basis, and $H$ for its coefficient matrix. Equation \eqref{sc:eq:G} gives
\begin{equation}\label{sc:eq:H}
\begin{aligned}
 \mathsf H f_j&=f_{j+1} &&(j\ne g-1,2g-1),\\
 \mathsf H f_{2g-1}&=-f_0,\\
 \mathsf H f_{g-1}&=f_g-\sum_{i=1}^{g-1}a_iq^{i-g}f_i
                  -cq^{-g}f_0
                  +\sum_{i=1}^{g-1}b_iq^{i-g}f_{2g-i}.
\end{aligned}
\end{equation}
By \eqref{sc:eq:bounds}, all coefficients lie in $W_q$: the Newton bounds are exactly what is needed to absorb the negative powers of $q$. Each column other than column $g-1$ has a single nonzero entry, equal to $1$ or $-1$; these entries lie in distinct rows and fill every row except row $g$. Column $g-1$ has coefficient $1$ in row $g$, and eliminating its other entries yields a permutation matrix with unit entries. Hence
\begin{equation}\label{sc:eq:Hunit}
 H\in\GL_{2g}(W_q).
\end{equation}

Let $L=\bigwedge^2H$ and $Q=Lz-I_{g(2g-1)}$. For each exterior-square index $P=(a,b)$, define
\begin{equation}\label{sc:eq:beta-gamma}
 \beta_P=h_a+h_b,\qquad
 \gamma_P=\beta_P+2j(a,b),\qquad
 S_\beta=\diag(q^{\beta_P}),\quad S_\gamma=\diag(q^{\gamma_P}).
\end{equation}
The change of basis, together with $q^2=p$, gives the exact factorization
\begin{equation}\label{sc:eq:factorization}
 \boxed{\quad\A=S_\beta^{-1}Q S_\gamma.\quad}
\end{equation}
Here $Q$ is integral over $\R_q$, since $H$ is.

\paragraph{Why $Q$ is invertible over $\R_q$.}
The idea is to look at $\overline Q$ from far away, at $z=\infty$, where the term $\overline Lz$ dominates and invertibility becomes visible. We first embed the residue division ring $\kappa=k(z;\sigma)$ into the division ring of skew Laurent series at $z=\infty$,
\[
 \mathcal K_\infty
 =\left\{\sum_{m\leq m_0}c_mz^m:c_m\in k\right\},
 \qquad za=\sigma(a)z.
\]
Such series may contain infinitely many negative powers of $z$, but their degrees are bounded above. Since $\sigma$ is an automorphism, multiplication with negative powers is defined by $z^{-1}a=\sigma^{-1}(a)z^{-1}$, and each coefficient of a product receives contributions from only finitely many pairs of terms.

The skew Laurent polynomial ring $k[z,z^{-1};\sigma]$ embeds naturally in this series ring. To see that the latter is a division ring, let $f$ be a nonzero series with leading term $a_dz^d$ and, keeping the order of multiplication, write
\[
 f=a_dz^d(1+u),\qquad \deg_z u\leq-1,
\]
where $u=0$ is also allowed. The formal geometric series gives
\[
 f^{-1}=\left(\sum_{m\geq0}(-u)^m\right)z^{-d}a_d^{-1}.
\]
Since $u^m$ has degree at most $-m$, each coefficient receives only finitely many contributions; the series is therefore well defined, and it is a two-sided inverse of $f$. In particular, every nonzero skew Laurent polynomial is invertible in $\mathcal K_\infty$. By the universal property of the Ore division ring of fractions, the natural inclusion extends to
\[
 \kappa=\operatorname{Frac}\bigl(k[z,z^{-1};\sigma]\bigr)
 \hookrightarrow\mathcal K_\infty.
\]
This map sends a right fraction $ab^{-1}$ to $a$ times the inverse of $b$ in $\mathcal K_\infty$; if the image vanishes, right multiplication by $b$ gives $a=0$, so the map is injective.

Now put $X=\overline Lz$. Since $\overline L$ is invertible, $X^{-1}=z^{-1}\overline L^{-1}$, whose entries have degree at most $-1$. Thus
\[
 Y=\sum_{m\geq1}X^{-m}
\]
is a well-defined formal series matrix, and telescoping gives
\[
 (X-I)Y=Y(X-I)=I.
\]
Hence $\overline Q=\overline Lz-I$ is invertible over $\mathcal K_\infty$. The argument is purely formal: it uses neither numerical convergence nor any commutation of $z$ with arbitrary coefficients.

If $\overline Q$ were not invertible over $\kappa$, linear algebra over a division ring would give a nonzero column vector $v\in\kappa^{g(2g-1)}$ with $\overline Qv=0$. Under the embedding above, $v$ remains nonzero over $\mathcal K_\infty$, contradicting invertibility there. Thus $\overline Q$ is already invertible over $\kappa$.

Finally, by the $q$-version of Lemma~\ref{sc:lem:smith}, an integral square matrix is invertible modulo $q$ if and only if all its Smith exponents vanish, since a positive exponent would produce a zero diagonal entry modulo $q$. Consequently,
\[
 Q\in\GL_{g(2g-1)}(\R_q).
\]
This is what licenses the block inverse formula used below. Invertibility of the complementary block $\widetilde D$ alone suffices to define the Schur complement $S$, but not to guarantee that $S^{-1}$ exists.

\subsection{An explicit complementary block that is always invertible}\label{sc:sec:5}
Rows and columns of $\A$ are both indexed by the pairs $(a,b)$ labeling the exterior basis vectors $e_a\wedge e_b$. We retain the following $g-1$ row indices $R_i$ and $g-1$ column indices $C_i$, in the order shown; they will index the rows and columns of the Schur complement:
\begin{equation}\label{sc:eq:retained}
 R_i=(0,g+i),\qquad C_i=(g,2g-i),\qquad 1\leq i\leq g-1.
\end{equation}
Put $R=\{R_i:1\leq i\leq g-1\}$ and $C=\{C_i:1\leq i\leq g-1\}$. Deleting from $\A$ the $g-1$ rows indexed by $R$ and the $g-1$ columns indexed by $C$, and arranging the remaining rows and columns in a fixed order, we obtain the complementary block
\[
 D=\A_{R^c,C^c}.
\]
In this subsection we prove that $D\in\GL_{g(2g-1)-g+1}(\R)$, and we describe explicitly the unit matching modulo $p$ that underlies this.

\paragraph{All parameters disappear modulo $p$.}
The parameters make the general matrix look complicated, but modulo $p$ they leave no trace. Let $G_0$ be the pure cyclic matrix obtained by setting all $a_i,b_i,c$ equal to zero, and let $\A_0=(p^{-1}\bigwedge^2G_0\,z-I)J$. Every parameter belongs to $pW$, and $G-G_0$ is supported in column $g-1$; the difference of the exterior squares is therefore linear in this single-column perturbation.

More explicitly, put $\Delta=G-G_0$. Then $\Delta e_{g-1}=pu$ for some $u\in M$, whereas $\Delta e_j=0$ for $j\ne g-1$. For any $a<b$, expansion gives
\[
\begin{aligned}
 \left(\bigwedge^2G-\bigwedge^2G_0\right)(e_a\wedge e_b)
 ={}& (\Delta e_a)\wedge(G_0e_b)
      +(G_0e_a)\wedge(\Delta e_b)\\
    & +(\Delta e_a)\wedge(\Delta e_b).
\end{aligned}
\]
Since $a\ne b$, the two indices cannot both equal $g-1$, so at least one of $\Delta e_a$ and $\Delta e_b$ vanishes. Hence the final, quadratic term vanishes identically, and each remaining term contains $\Delta$ only once; this is the asserted linearity, and in particular no product of two parameters occurs. By definition,
\[
 \A-\A_0=p^{-1}\left(\bigwedge^2G-\bigwedge^2G_0\right)zJ.
\]
Columns whose source index does not contain $g-1$ are unchanged. If the source index contains $g-1$ and its other index is $j$, the change in the exterior square is $\pm(pu)\wedge Ge_j$, with the sign determined by the order of the exterior factors.
\begin{itemize}
\item If $j<g$, both source indices are less than $g$, so right multiplication by $J$ supplies a further factor $p$ in this column; together with the factor $p$ in the perturbation, the total factor is $p^{-1}\cdot p\cdot p=p$.
\item If $j\geq g$, the corresponding entry of $J$ is $1$, but \eqref{sc:eq:G} gives $Ge_j\in pM$; the total factor is again $p^{-1}\cdot p\cdot p=p$.
\end{itemize}
Since $zp=pz$, the Frobenius factor $z$ does not disturb this divisibility. Therefore
\begin{equation}\label{sc:eq:pure-reduction}
 \A-\A_0\in pM_{g(2g-1)}(L_0).
\end{equation}
Put $D_0=(\A_0)_{R^c,C^c}$; then $D\equiv D_0\pmod p$. Since an integral square matrix is invertible over $\R$ if and only if its reduction modulo $p$ is invertible over the residue division ring $\kappa$, it suffices to prove that $\overline{D_0}$ is invertible over $\kappa$.

The pure matrix $G_0$ is a cyclic shift with coefficients $1$, $p$, and $-p$, and its exterior square permutes, up to coefficients, the basis vectors indexed by the set of pairs
\[
 \mathcal I=\{(a,b):0\leq a<b<2g\},\qquad |\mathcal I|=g(2g-1).
\]
Indeed, $G_0e_j$ is a nonzero multiple of $e_{j+1\bmod 2g}$, so $\bigwedge^2G_0$ sends $e_a\wedge e_b$ to a nonzero multiple of the basis vector indexed by $(a+1,b+1)$, with both coordinates reduced modulo $2g$ and then arranged in increasing order. Recording only the target index, and ignoring the coefficient for the moment, gives a permutation of $\mathcal I$, whose orbits organize everything that follows. Note that this permutation comes from $G_0$ alone: the exterior square of $G$ itself, with its parameters, generally sends a basis vector to a linear combination of several basis vectors.

If index pairs are viewed as unordered pairs of points on the circle $\mathbf Z/(2g)$, the permutation is simply a rotation. It preserves circular distance and partitions the $g(2g-1)$ pairs into one orbit of length $2g$ for each distance $1\leq d<g$, together with a single antipodal orbit of length $g$.

After simultaneously ordering the rows and columns by these orbits, $\A_0$ is block diagonal with $g$ blocks:
\[
 \A_0=\diag(M_1,\ldots,M_{g-1},M_{\mathrm{ant}}).
\]
The rows and columns of $M_i$ are both indexed by the non-antipodal orbit of distance $g-i$, which contains both $C_i$ and $R_i$; thus $M_i$ has size $2g\times2g$. The antipodal block $M_{\mathrm{ant}}$ has size $g\times g$. The block sizes sum to $(g-1)\cdot2g+g=g(2g-1)$.

Let $D_i$ be the $(2g-1)\times(2g-1)$ matrix obtained from $M_i$ by deleting the row indexed by $R_i$ and the column indexed by $C_i$. None of the selected rows or columns belongs to the antipodal orbit, so in the corresponding ordering,
\[
 D_0=\diag(D_1,\ldots,D_{g-1},M_{\mathrm{ant}}).
\]
It therefore suffices to show that each truncated block $D_i$ and the intact antipodal block $M_{\mathrm{ant}}$ are invertible modulo $p$. The next two paragraphs treat these in turn.

\paragraph{The unique matching on each non-antipodal orbit.}
For $1\leq i<g$, take the orbit of distance $d=g-i$ and put
\[
 P_t=C_i+(t,t)\quad(\bmod\,2g),\qquad 0\leq t<2g.
\]
Coordinates are added and reduced modulo $2g$ separately and then put in increasing order; thus $P_0=C_i$ and $P_i=R_i$. The edge $P_t\to P_{t+1}$ of the pure operator $T_0=p^{-1}\bigwedge^2F_0$ has valuation $+1$ exactly when $0\leq t<i$, that is, when both source coordinates lie in the second half. Each column has only the diagonal entry $-J_{P_t}$ and the shift entry $\pm p^{\nu(T_{0,t})}zJ_{P_t}$.

To display the block $M_i$ explicitly, arrange both its rows and its columns in the following four segments (the notation $P_t$ depends on the fixed index $i$):
\[
 \underbrace{P_0,\ldots,P_{i-1}}_{i}
 \ \big|\ \underbrace{P_i,\ldots,P_{g-1}}_{g-i}
 \ \big|\ \underbrace{P_g,\ldots,P_{g+i-1}}_{i}
 \ \big|\ \underbrace{P_{g+i},\ldots,P_{2g-1}}_{g-i}.
\]
In this order, the block $M_i$ has the following schematic form:
\begingroup
\small
\setlength{\arraycolsep}{3pt}
\renewcommand{\arraystretch}{1.1}
\[
M_i=\left(
\begin{array}{ccc|ccc|ccc|ccc}
{\color{teal}-1} &  &  &  &  &  &  &  &  &  &  & z \\
{\color{teal}pz} & \ddots &  &  &  &  &  &  &  &  &  &  \\
 & \ddots & -1 &  &  &  &  &  &  &  &  &  \\ \hline
 &  & {\color{orange}pz} & {\color{orange}-1} &  &  &  &  &  &  &  &  \\
 &  &  & z & \ddots &  &  &  &  &  &  &  \\
 &  &  &  & \ddots & -1 &  &  &  &  &  &  \\ \hline
 &  &  &  &  & z & -p &  &  &  &  &  \\
 &  &  &  &  &  & z & \ddots &  &  &  &  \\
 &  &  &  &  &  &  & \ddots & -p &  &  &  \\ \hline
 &  &  &  &  &  &  &  & z & -1 &  &  \\
 &  &  &  &  &  &  &  &  & z & \ddots &  \\
 &  &  &  &  &  &  &  &  &  & \ddots & -1
\end{array}
\right).
\]
\endgroup
The nonzero entries in column $C_i=P_0$ are marked in {\color{teal}teal}, and those in row $R_i=P_i$ in {\color{orange}orange}. When $i=1$, the two meet at the shift entry $pz$, which takes the row color {\color{orange}orange}.
Blank entries are zero, and the four diagonal blocks have sizes $i,g-i,i,g-i$, respectively. Dots indicate continuation of the pattern; a diagonal block of size $1$ consists of a single diagonal entry, the connecting entries between blocks being unchanged. With our sign convention for $G_0$, every shift entry carries a positive sign: on wrapping around to zero, the minus sign cancels the sign from reordering the exterior factors. Here $C_i=P_0$ is the first column and $R_i=P_i$ is the first row of the second segment; deleting the first column and row $i+1$ gives $D_i$.
A direct calculation, keeping the remaining rows and columns in their original order, gives
\[
 \det D_i=(-1)^{i-1}z^{2g-i}.
\]
The entries of $D_i$ lie in the commutative subring $\mathbf Z_p[z]$, so here the ordinary determinant is legitimate.

After deleting column $P_0$ and row $P_i$, the unique perfect matching is
\[
 \begin{cases}
 \text{column }P_t\longmapsto\text{row }P_t,&1\leq t<i,\\
 \text{column }P_t\longmapsto\text{row }P_{t+1},&i\leq t<2g.
 \end{cases}
\]
The first group uses the diagonal units $-1$. In the second group the source pair does not lie in the second half, so every negative valuation of $T_0$ is exactly cancelled by $J$, and all shift entries are the units $\pm z$. Once the deletion has been made, the matching is forced link by link, starting from the endpoints; hence the corresponding matrix can be reduced to the identity by elimination with unit pivots.

\paragraph{The antipodal orbit.}
Order the rows and columns as $(0,g),(1,g+1),\ldots,(g-1,2g-1)$. Each index contains exactly one coordinate from each half, so $J$ is the identity on this orbit and every shift coefficient of $T_0$ is $1$. On the final step around the orbit, the minus sign in $G_0e_{2g-1}=-pe_0$ cancels the sign from reordering the exterior factors. Thus the antipodal block is
\[
 M_{\mathrm{ant}}=
 \begin{pmatrix}
 -1&0&\cdots&0&z\\
 z&-1&\cdots&0&0\\
 0&z&\ddots&\vdots&\vdots\\
 \vdots&\ddots&\ddots&-1&0\\
 0&\cdots&0&z&-1
 \end{pmatrix}_{g\times g}.
\]
The diagonal entries are $-1$, the entries immediately below the diagonal and in the upper-right corner are $z$, and all other entries are zero. For $g=2$, this is $\left(\begin{smallmatrix}-1&z\\z&-1\end{smallmatrix}\right)$. A direct calculation gives
\[
 \det M_{\mathrm{ant}}=(-1)^{g-1}(z^g-1).
\]
This calculation again takes place in the commutative subring $\mathbf Z_p[z]$. Modulo $p$ the polynomial $z^g-1$ is still nonzero in $\kappa$, also when $p=2$, so the antipodal block is invertible modulo $p$. Together with the invertibility of the blocks $D_i$, this shows that $D_0$ is invertible over $\R$, and \eqref{sc:eq:pure-reduction} then gives the invertibility of $D$.

\subsection{Integrality of the weighted Schur complement}\label{sc:sec:6}
With the complementary block first and the retained indices last, write
\[
 \A=\begin{pmatrix}D&E_0\\F_0&G_0'\end{pmatrix},\qquad
 B=G_0'-F_0D^{-1}E_0.
\]
Here $E_0,F_0,G_0'$ are merely names for the blocks of this decomposition. Since $D$ is invertible, integral row and column operations give
\begin{equation}\label{sc:eq:block-reduction}
 \A\ \sim_{\R}\ \diag(I_{g(2g-1)-g+1},B).
\end{equation}
Correspondingly, put $\widetilde D=Q_{R^c,C^c}$, and let $S$ be the Schur complement of this complementary block in $Q$.

\paragraph{Why the weighted complementary block also has an integral inverse.}
The block $\widetilde D$ is integral, but integrality alone says nothing about its inverse. What rescues the argument is an exact balance: on the complementary block, the row weights and the column weights have the same sum. Over all indices, the weights differ by
\begin{equation}\label{sc:eq:total-weights}
 \sum_P\gamma_P-\sum_P\beta_P
 =2\binom g2=g(g-1).
\end{equation}
The retained indices satisfy
\[
 \beta_{R_i}=g-i,\qquad \gamma_{C_i}=g+i,
\]
so
\begin{equation}\label{sc:eq:retained-weights}
 \sum_{i=1}^{g-1}\gamma_{C_i}-\sum_{i=1}^{g-1}\beta_{R_i}
 =2\sum_{i=1}^{g-1}i=g(g-1).
\end{equation}
Recall that, for a matrix $C$ invertible over the division ring of fractions, we write $\delta_q(C)$ for the $q$-valuation of its Dieudonn\'e determinant, normalized by $v_q(q)=1$. If $C$ is integral with $q$-Smith diagonal entries $q^{e_1},\ldots,q^{e_m}$, then $\delta_q(C)=\sum_{j=1}^m e_j$; in particular, $\delta_q(C)=0$ for an integral invertible matrix. It satisfies $\delta_q(C_1C_2)=\delta_q(C_1)+\delta_q(C_2)$, and for a diagonal matrix it is the sum of the $q$-valuations of the diagonal entries.

Restricting \eqref{sc:eq:factorization} to the complementary block gives
\[
 D=(S_\beta)_{R^c,R^c}^{-1}\,\widetilde D\,(S_\gamma)_{C^c,C^c}.
\]
The inverse weight on the left contributes $-\sum_{R^c}\beta_P$, the weight on the right contributes $\sum_{C^c}\gamma_P$, and additivity under multiplication gives
\[
 \delta_q(D)
 =-\sum_{R^c}\beta_P+\delta_q(\widetilde D)+\sum_{C^c}\gamma_P.
\]
By \eqref{sc:eq:total-weights}--\eqref{sc:eq:retained-weights}, the two complementary weight sums agree, and $\delta_q(D)=0$ because $D$ is invertible. Hence $\delta_q(\widetilde D)=0$, and the $q$-version of Lemma~\ref{sc:lem:smith} gives
\begin{equation}\label{sc:eq:Dtildeunit}
 \widetilde D\in\GL_{g(2g-1)-g+1}(\R_q).
\end{equation}
Thus $S$ is integral, and since $Q$ is invertible by Subsection~\ref{sc:sec:4}, so is $S$.

\paragraph{The exact weights of the small matrix.}
When \eqref{sc:eq:factorization} is substituted, in order, into the Schur complement formula, the diagonal weights on the intermediate complementary block cancel, and since $q$ is central we obtain
\begin{equation}\label{sc:eq:weighted-B}
 B_{ij}=q^{-\beta_{R_i}}S_{ij}q^{\gamma_{C_j}}
       =q^{i+j}S_{ij},\qquad
 B=P S P,\quad P=\diag(q,q^2,\ldots,q^{g-1}).
\end{equation}
In particular, $\vq(B_{ij})\geq i+j$. This is only a lower bound. To see every step of the staircase, we must also show that each normalized pivot of the elimination is a unit; the next subsection supplies a nonvanishing argument that is blind to the parameter values.

\subsection{Reduction modulo \texorpdfstring{$q$}{q}, then expansion of the inverse at infinity}\label{sc:sec:7}
In this subsection we reduce $H,L,Q,\widetilde D,S$ modulo $q$ and denote reduction by a bar. By the preceding two subsections, $\overline Q$, $\overline{\widetilde D}$, and $\barS$ are all invertible over $\kappa=k(z;\sigma)$.

As in Subsection~\ref{sc:sec:4}, we embed $\kappa$ in the division ring of skew Laurent series at $z=\infty$,
\[
 \mathcal K_\infty
 =\left\{\sum_{m\leq m_0}c_mz^m:c_m\in k\right\},
 \qquad za=\sigma(a)z.
\]
Here $O(z^{-d})$ denotes a formal series of the form
\[
 \sum_{m\geq d}c_mz^{-m}
 =c_dz^{-d}+c_{d+1}z^{-(d+1)}+\cdots.
\]
Only the powers $z^{-d},z^{-(d+1)},\ldots$ may occur; there are no terms of degree greater than $-d$, and any of the coefficients may be zero. For matrices, $O(z^{-d})$ means that every entry has this form. For example, $I+O(z^{-1})$ is a matrix series with constant term equal to the identity matrix and all remaining terms involving strictly negative powers of $z$. This notation concerns formal degrees, not numerical convergence.

Since $\overline L$ is invertible, the inverse of $\overline Q$ expands as
\begin{equation}\label{sc:eq:inverse-series}
 \overline Q^{-1}
  =(\overline Lz-I)^{-1}
  =\sum_{m\geq1}(\overline Lz)^{-m}.
\end{equation}
The coefficient of $z^{-m}$ is the coefficient matrix of the semilinear inverse iterate $\bigwedge^2\overline{\mathsf H}^{\,-m}$, with the correct $\sigma^{-m}$-twist.

\paragraph{The first $i$ steps avoid the perturbation.}
Here lies the heart of the argument: walking backwards along $\mathsf H$, one meets the parameters at a single gate only. By \eqref{sc:eq:H}, in computing $\mathsf H^{-1}f_j$ for $j\ne g$, the coefficient of the special column must vanish, because the target has zero entry in row $g$ and the special column is the only column with a nonzero entry in that row. Each such inverse image is therefore a pure predecessor, and the only inverse image that can involve parameters is $\mathsf H^{-1}f_g$.

Therefore, for $1\leq m\leq i\leq g-1$, we have the exact identities
\begin{equation}\label{sc:eq:inverse-paths}
 \mathsf H^{-m}f_0=-f_{2g-m},\qquad
 \mathsf H^{-m}f_{g+i}=f_{g+i-m}.
\end{equation}
Along these paths $f_g$ is reached, if at all, only at the final step, and its own inverse image is never needed. The only coefficients encountered are $\pm1$, so Frobenius twists, however arbitrary, leave these formulas unchanged. Taking exterior products gives
\[
 (\bigwedge^2\mathsf H)^{-m}(f_0\wedge f_{g+i})
 =f_{g+i-m}\wedge f_{2g-m}.
\]
When $m<i$, the smaller index exceeds $g$, so the coefficient at every $C_j$ is zero; when $m=i$, the result is exactly $C_i$, with coefficient $1$. Hence
\begin{equation}\label{sc:eq:forced-term}
 (\overline Q^{-1})_{C_j,R_i}
 =\delta_{ji}z^{-i}+O(z^{-i-1}).
\end{equation}

\paragraph{All leading principal blocks are invertible.}
The block inverse formula gives $\barS^{-1}=(\overline Q^{-1})_{C,R}$. Put $Z=\diag(z,z^2,\ldots,z^{g-1})$. Keeping track of the order of multiplication, \eqref{sc:eq:forced-term} gives
\begin{equation}\label{sc:eq:principal}
 \barS^{-1}Z=I+O(z^{-1}),\qquad
 Z^{-1}\barS=I+O(z^{-1}).
\end{equation}
For each $1\leq k\leq g-1$, the upper-left $k\times k$ block of the second expression is $I_k+O(z^{-1})$ and hence invertible over $\mathcal K_\infty$; therefore $\barS_{[1,k],[1,k]}$ is invertible over $\kappa$ as well. It is essential to reduce modulo $q$ first: what we prove is a unit condition in the residue division ring, not a $p$-valuation inferred from a leading term in characteristic zero.

\subsection{Pivots, one step at a time, and descent from \texorpdfstring{$q$}{q} to \texorpdfstring{$p$}{p}}\label{sc:sec:8}
Since $S$ is integral and all its leading principal blocks are invertible modulo $q$, Gaussian elimination can be performed without row or column exchanges, with a unit pivot at every step.

More explicitly, the reduction of the first pivot $S_{11}$ is nonzero, so $S_{11}$ is a unit, and the Schur complement left after eliminating the first row and column is again integral. Its leading principal block of size $k-1$ is invertible exactly when the leading principal block of size $k$ of the original matrix is. Induction yields a factorization
\begin{equation}\label{sc:eq:LDU}
 S=L_s\Delta U_s,\qquad
 \Delta=\diag(d_1,\ldots,d_{g-1}),\quad d_i\in\R_q^\times,
\end{equation}
where $L_s$ and $U_s$ are lower and upper unitriangular, respectively, and all products are taken in the order shown.

From $B=PSP$, we obtain
\begin{equation}\label{sc:eq:weighted-LDU}
 B=(PL_sP^{-1})(P\Delta P)(P^{-1}U_sP).
\end{equation}
The entry in a lower triangular position $(i,j)$, $i>j$, of the left factor is
\[
 q^{i-j}(L_s)_{ij},
\]
and the entry in an upper triangular position $(i,j)$, $j>i$, of the right factor is
\[
 q^{j-i}(U_s)_{ij}.
\]
These entries are integral and both factors are still unitriangular, so \eqref{sc:eq:weighted-LDU} is a legitimate integral row and column equivalence, giving
\begin{equation}\label{sc:eq:q-smith}
 B\ \sim_{\R_q}\ \diag(q^2d_1,q^4d_2,\ldots,q^{2g-2}d_{g-1})
 \ \sim_{\R_q}\ \diag(q^2,q^4,\ldots,q^{2g-2}).
\end{equation}
The $i$th weighted pivot has $q$-valuation exactly $2i$: here, at last, are the steps of the staircase. Together with \eqref{sc:eq:block-reduction}, this shows that the Smith exponents of $\A$ over $\R_q$ are
\[
 \underbrace{0,\ldots,0}_{g(2g-1)-g+1},\ 2,4,\ldots,2g-2.
\]

\paragraph{There is no need to descend each weighted change of basis.}
The weights were scaffolding, and they can now be taken down. The original matrix $\A$ is integral over $\R$ and of full rank, so it has a $p$-Smith form over $\R$. Extending scalars to $\R_q$ keeps units as units and turns $p^e$ into $q^{2e}$; thus the $q$-Smith exponents of $\A$ are twice its $p$-exponents, and uniqueness in Lemma~\ref{sc:lem:smith} gives
\begin{equation}\label{sc:eq:p-smith}
 \boxed{\quad\A\ \sim_{\R}\
 \diag\bigl(I_{g(2g-1)-g+1},p,p^2,\ldots,p^{g-1}\bigr).\quad}
\end{equation}
This descent uses only extension of scalars and uniqueness of the exponents; the $q$-weight matrices themselves never need to descend to $\R$.

By Lemma~\ref{sc:lem:bridge}, \eqref{sc:eq:p-smith} immediately implies
\[
 \U_A\sim\W_1\times\W_2\times\cdots\times\W_{g-1}.
\]
This completes the matrix proof of Theorem~\ref{thm:staircase} for $g\ge2$. At no point have we divided by $2$, nor moved an arbitrary Witt coefficient past $z$.

\subsection{The full Brauer group and the precise meaning of the conclusion}\label{sc:sec:9}
\paragraph{No divisible part is omitted in the supersingular case.}
Recall the standard structure formulas for the Brauer group of an abelian variety~\cite[Introduction]{GSY}:
\begin{align*}
 \Br(A)[\ell^\infty]&\simeq(\mathbf Q_\ell/\mathbf Z_\ell)^{b_2-\rho}
 &&(\ell\ne p),\\
 \Br(A)[p^\infty]&\simeq(\mathbf Q_p/\mathbf Z_p)^{r_2-\rho}\oplus\U_A(k).
\end{align*}
Here $r_2$ is the multiplicity of slope $1$ in $H^2_{\cris}$. In the supersingular case every slope of $H^2_{\cris}$ equals $1$, so $r_2=b_2=g(2g-1)$.

Moreover, a supersingular $A$ is isogenous to a power $E_0^g$ of a supersingular elliptic curve, and its rational N\'eron--Severi group can be described by the corresponding Rosati-symmetric matrices: each of the $g$ diagonal entries contributes one dimension, and each off-diagonal pair contributes four dimensions from the four-dimensional quaternion algebra $\operatorname{End}^0(E_0)$. Thus
\[
 \rho(A)=\rho(E_0^g)=g+4\binom g2=g(2g-1)=b_2.
\]
Both divisible summands therefore vanish, and $\Br(A)=\U_A(k)$: in the supersingular case nothing lies outside the unipotent part. When $g=1$, we have $H^2_{\cris}=W(-1)$ and $F=p\sigma$, so $E^1=E$ and $\U_A=\coker(\sigma-1:W\to W)=0$, surjectivity being once more the Lang equation. Thus the elliptic curve fits the pattern too: its staircase is empty.

\paragraph{Dimensions of all images under powers of $p$.}
By Theorem \ref{thm:staircase}, for $0\leq s\leq g-1$,
\begin{equation}\label{sc:eq:dimension-sequence}
 \boxed{\quad\dim(p^s\U_A)
 =\sum_{i=1}^{g-1}\max(i-s,0)=\binom{g-s}{2}.\quad}
\end{equation}
For $s\geq g-1$, this dimension is zero. Correspondingly,
\[
 \dim\U_A=\binom g2,\qquad
 \dim\U_A[p]=g-1,\qquad
 \dim\U_A[p^s]=\frac{s(2g-s-1)}2\quad(0\leq s\leq g-1).
\]
These numbers are consequences of the entire staircase, not merely of its two coarsest features: the proof never infers the intermediate lengths from the total dimension and the number of factors, and in higher dimension such an inference would not be unique.

\paragraph{The isogeny type is not the full isomorphism class.}
Recall that $\sim$ denotes equivalence modulo finite kernels and cokernels. We do not assert that $\U_A$ is always isomorphic to this Witt product, nor that the full domino, the gluing data of the gauge, or the component groups of the finite $p$-kernels are independent of the coefficients. Different domino types may well give the same staircase isogeny type: the staircase is the silhouette of $\U_A$, not its portrait.

\paragraph{Why the parameters cannot change the staircase.}
It is worth pausing on why the parameters, for all their freedom, cannot move a single step. Three facts conspire. The Newton bounds make every weighted perturbation integral; the matching on the complementary block compresses the large matrix to size $g-1$; and along each short inverse path the first nonzero coefficient is forced to be $1$. The last fact controls every intermediate pivot at once, so it covers not only the pure cyclic examples and general parameter points, but also special points where parameters cancel, and arbitrary Witt coefficients that are not fixed by Frobenius.

\section{Crystalline invariants for the classification}\label{sec:classification-invariants}
We now turn from a single family to all abelian fourfolds and fivefolds, and assemble the crystalline invariants that will sort them.

\subsection{The general Nygaard pencil}
For an arbitrary abelian variety, set
\[
 E=\bigwedge^2M,\qquad T=p^{-1}F_E,\qquad E^1=\{x\in E:T(x)\in E\}.
\]
The crystalline cokernel formula and boundedness of~\cite[Proposition 1.5(ii), Corollary 1.7]{GSY} identify $\U_A$ with
\begin{equation}\label{eq:coker}
 \coker(T-1:E^1\longrightarrow E).
\end{equation}
The finite-Witt localization argument of Lemma~\ref{sc:lem:bridge} applies verbatim after a sufficiently large finite truncation; in general, the boundedness this requires is supplied by~\cite{GSY}, and no isoclinicity assumption is needed. The positive Smith exponents over $\R$ are therefore precisely the Witt lengths. As before, $\kappa=k(z;\sigma)$ denotes the residue division ring.

Choose a normal decomposition $M=T_0\oplus L_0$, with both summands of rank $g$, such that $VM=pT_0\oplus L_0$, and write
\[
 F=U\diag(I_g,pI_g)\sigma,\qquad U\in\GL_{2g}(W).
\]
Order the exterior-square coordinates as $TT,TL,LL$, and put
\[
 J=\diag(pI_{TT},I_{TL},I_{LL}),\qquad
 K_0=\diag(I_{TT},I_{TL},pI_{LL}).
\]
Then the integral Nygaard pencil computing~\eqref{eq:coker} is
\begin{equation}\label{eq:pencil}
 \mathcal A_U=(\bigwedge^2U)zK_0-J.
\end{equation}
No division by $2$ occurs. The partition can be read off from the dimensions $h_m=\dim(\U_A/p^m\U_A)$: with $h_0=0$,
\[
 h_m=\sum_i\min(m,n_i),\quad
 h_m-h_{m-1}=\#\{i:n_i\ge m\},\quad
 2h_m-h_{m-1}-h_{m+1}=\#\{i:n_i=m\}.
\]
In particular, $r=\corank_\kappa\overline{\mathcal A_U}$.

\subsection{Ordinary reduction and the dimension formula}
Over an algebraically closed field, the ordinary \'etale and multiplicative parts split off integrally, and neither their exterior squares nor their mixed tensors with the local-local part contribute to the unipotent group~\cite[Corollaries 2.12--2.13]{GSY}. We may therefore discard the $f$ ordinary slope pairs and work on the local-local summand, of height $2(g-f)$.
If $\lambda_1,\ldots,\lambda_{2g}$ are the slopes of $H^1_{\cris}$, then~\cite[Theorem 3.1]{GSY} gives
\begin{equation}\label{eq:dimension}
 D=\binom g2-\sum_{i<j}\max(1-\lambda_i-\lambda_j,0).
\end{equation}
Slope symmetry, together with the divisibility of each multiplicity by the denominator of its slope, leaves three Newton polygons for $g=4,f=0$ and five for $g=5,f=0$. They are listed in Tables~\ref{tab:fourfold} and~\ref{tab:fivefold}, and substitution in~\eqref{eq:dimension} gives $D=3,4,6$ and $D=4,5,7,8,10$, respectively.

\begin{longtable}{@{}c p{.34\textwidth} c c l@{}}
\caption{Fourfold classification. The $f$ ordinary slope pairs are omitted.}\label{tab:fourfold}\\
\toprule
$f$&Remaining slopes of $H^1$&$D$&$r$&Partition\\\midrule\endfirsthead
\toprule $f$&Remaining slopes of $H^1$&$D$&$r$&Partition\\\midrule\endhead
$4,3$&None, or $(1/2)^2$&0&0&$[]$\\
2&$(1/2)^4$&1&1&$[1]$\\
1&$(1/3)^3,(2/3)^3$&2&2&$[1^2]$\\
1&$(1/2)^6$&3&2&$[1,2]$\\
1&$(1/2)^6$&3&3&$[1^3]$\\
0&$(1/4)^4,(3/4)^4$&3&3&$[1^3]$\\
0&$(1/3)^3,(1/2)^2,(2/3)^3$&4&3&$[1^2,2]$\\
0&$(1/3)^3,(1/2)^2,(2/3)^3$&4&4&$[1^4]$\\
0&$(1/2)^8$&6&3&$[1,2,3]$\\
0&$(1/2)^8$&6&4&$[1^2,2^2]$\\
0&$(1/2)^8$&6&5&$[1^4,2]$\\
0&$(1/2)^8$&6&6&$[1^6]$\\\bottomrule
\end{longtable}

\begin{longtable}{@{}p{.40\textwidth} c c l@{}}
\caption{Fivefold classification with $f=0$. For $f>0$, the possible partitions are exactly the eleven fourfold types.}\label{tab:fivefold}\\
\toprule $H^1$ slopes&$D$&$r$&Partition\\\midrule\endfirsthead
\toprule $H^1$ slopes&$D$&$r$&Partition\\\midrule\endhead
$(1/5)^5,(4/5)^5$&4&4&$[1^4]$\\
$(1/4)^4,(1/2)^2,(3/4)^4$&5&4&$[1^3,2]$\\
$(1/4)^4,(1/2)^2,(3/4)^4$&5&5&$[1^5]$\\
$(1/3)^3,(1/2)^4,(2/3)^3$&7&4&$[1^2,2,3]$\\
$(1/3)^3,(1/2)^4,(2/3)^3$&7&5&$[1^3,2^2]$\\
$(1/3)^3,(1/2)^4,(2/3)^3$&7&6&$[1^5,2]$\\
$(1/3)^3,(1/2)^4,(2/3)^3$&7&7&$[1^7]$\\
$(2/5)^5,(3/5)^5$&8&4&$[1,2^2,3]$\\
$(2/5)^5,(3/5)^5$&8&5&$[1^2,2^3]$\\
$(2/5)^5,(3/5)^5$&8&6&$[1^4,2^2]$\\
$(2/5)^5,(3/5)^5$&8&7&$[1^6,2]$\\
$(2/5)^5,(3/5)^5$&8&8&$[1^8]$\\
$(1/2)^{10}$&10&4&$[1,2,3,4]$\\
$(1/2)^{10}$&10&5&$[1,2^3,3]$ or $[1^2,2,3^2]$\\
$(1/2)^{10}$&10&6&$[1^3,2^2,3]$\\
$(1/2)^{10}$&10&7&$[1^4,2^3]$\\
$(1/2)^{10}$&10&8&$[1^6,2^2]$\\
$(1/2)^{10}$&10&9&$[1^8,2]$\\
$(1/2)^{10}$&10&10&$[1^{10}]$\\\bottomrule
\end{longtable}
The fivefold count is therefore $11+2+4+5+8=30$; the type $[1^4]$ in the first row is not new, being already among the eleven fourfold types.

\subsection{The first Bockstein}\label{subsec:first-bockstein}
Write $\mathcal A$ for the Nygaard pencil~\eqref{eq:pencil}, and let $N$ be its size. We work over the discrete valuation ring $\R$, whose central uniformizer is $p$ and whose residue division ring is $\kappa=\R/p\R$. Matrices act on column vectors in free right $\R$-modules, and a bar denotes reduction modulo $p$. The matrix $\mathcal A$ has full rank over $\D$; its positive Smith exponents $n_1,\ldots,n_r$ are the Witt lengths. Reduction modulo $p$ gives
\[
 r=\dim_\kappa\ker\overline{\mathcal A}
  =\dim_\kappa\coker\overline{\mathcal A}.
\]
Indeed, every positive power of $p$ dies modulo $p$, so the reduction counts the positive exponents without seeing their values. The first Bockstein looks one $p$-adic level deeper and counts those equal to one.

\paragraph{Definition and independence of the lift.}
For $x\in\ker\overline{\mathcal A}$, choose any lift $\widetilde x\in\R^N$. Since $\mathcal A\widetilde x\in p\R^N$, the vector $p^{-1}\mathcal A\widetilde x$ is integral. Define
\begin{equation}\label{eq:first-bockstein-map}
 \beta_1:\ker\overline{\mathcal A}\longrightarrow\coker\overline{\mathcal A},
 \qquad
 \beta_1(x)=\bigl[\overline{p^{-1}\mathcal A\widetilde x}\bigr].
\end{equation}
Thus one lifts $x$, applies $\mathcal A$, divides by $p$, reduces modulo $p$, and takes the resulting class in the cokernel. If the lift is replaced by $\widetilde x+py$, centrality of $p$ gives
\[
 \overline{p^{-1}\mathcal A(\widetilde x+py)}
 =\overline{p^{-1}\mathcal A\widetilde x}
  +\overline{\mathcal A}\,\overline y.
\]
The two vectors therefore have the same class in the cokernel, so $\beta_1$ is well defined; it is a homomorphism of right $\kappa$-vector spaces.

\paragraph{The connecting map in the snake lemma.}
The first Bockstein is the connecting map obtained by applying the snake lemma to the following commutative diagram of right $\R$-modules with exact rows. Put $\mathcal A_2=\mathcal A\bmod p^2$, let $\pi$ be reduction modulo $p$, and define $\iota(x)=p\widetilde x\bmod p^2$ for any lift $\widetilde x$ of $x\in\kappa^N$. Then
\[
\begin{array}{ccccccccc}
0&\longrightarrow&\kappa^N&\xrightarrow{\;\iota\;}&
(\R/p^2\R)^N&\xrightarrow{\;\pi\;}&\kappa^N&\longrightarrow&0\\[2pt]
&&\big\downarrow{\scriptstyle\overline{\mathcal A}}&&
\big\downarrow{\scriptstyle\mathcal A_2}&&
\big\downarrow{\scriptstyle\overline{\mathcal A}}\\[2pt]
0&\longrightarrow&\kappa^N&\xrightarrow{\;\iota\;}&
(\R/p^2\R)^N&\xrightarrow{\;\pi\;}&\kappa^N&\longrightarrow&0.
\end{array}
\]
Centrality of $p$ ensures commutativity of the left square; the right square commutes by reduction. To compute the connecting map, lift $x\in\ker\overline{\mathcal A}$ to the middle term and apply $\mathcal A_2$. The result lies in $\ker\pi=\im\iota$. Applying $\iota^{-1}$ to this result means dividing an integral representative by $p$ and then reducing modulo $p$. Passing to the cokernel therefore gives
\[
 \delta(x)=\bigl[\overline{p^{-1}\mathcal A\widetilde x}\bigr]
 =\beta_1(x).
\]
Thus the explicit definition~\eqref{eq:first-bockstein-map} is precisely the snake-lemma connecting map.

\paragraph{The obstruction to lifting a kernel vector modulo $p^2$.}
The snake lemma gives the exact sequence
\[
 \ker\mathcal A_2\xrightarrow{\;\pi\;}
 \ker\overline{\mathcal A}\xrightarrow{\;\beta_1\;}
 \coker\overline{\mathcal A}.
\]
Consequently $\ker\beta_1=\pi(\ker\mathcal A_2)$: a vector in the residue kernel lies in $\ker\beta_1$ exactly when it lifts to a kernel vector modulo $p^2$. Since every lift of $x$ modulo $p^2$ is represented by $\widetilde x+py$ for some $y\in\R^N$, this says
\begin{equation}\label{eq:first-bockstein-obstruction}
 \beta_1(x)=0
 \quad\Longleftrightarrow\quad
 \mathcal A(\widetilde x+py)\equiv0\pmod{p^2}
 \quad\text{for some }y\in\R^N.
\end{equation}
Thus $\beta_1$ measures the obstruction to lifting a solution modulo $p$ to a solution modulo $p^2$.

\begin{lemma}\label{lem:bockstein}
The first Bockstein satisfies
\[
 \rk_\kappa\beta_1=\#\{i:n_i=1\},\qquad
 \dim_\kappa\ker\beta_1=\#\{i:n_i\ge2\}.
\]
\end{lemma}
\begin{proof}
Integral invertible row and column transformations induce isomorphisms on the residue kernels and cokernels and carry the Bockstein to the corresponding map in the new coordinates. We may therefore use the Smith form
\[
 \diag(I_{N-r},p^{n_1},\ldots,p^{n_r}).
\]
The unit block contributes neither a kernel nor a cokernel modulo $p$. On the remaining coordinates, division by $p$ followed by reduction gives
\[
 \diag\bigl(\overline{p^{n_1-1}},\ldots,\overline{p^{n_r-1}}\bigr).
\]
Its $i$th entry is $1$ when $n_i=1$ and $0$ when $n_i\ge2$, proving both assertions. This uses Smith reduction over $\R$ and preserves the order of multiplication throughout.
\end{proof}

For example, if $\mathcal A=\diag(1,p,p^2,p^4)$, then its residue kernel and cokernel both have dimension three. In the coordinates corresponding to the last three entries, the first Bockstein has matrix
\[
 B_1=\diag(1,0,0).
\]
It sees the exponent-one direction, while the exponent-two and exponent-four directions both lie in its kernel; telling these two apart would require looking deeper still.

\paragraph{A matrix formula for computation.}
Choose an integral reference matrix $\mathcal A^{(0)}$ such that
\[
 \overline{\mathcal A^{(0)}}=\overline{\mathcal A},\qquad
 \rk_{\D}\mathcal A^{(0)}=\rk_\kappa\overline{\mathcal A}=N-r.
\]
Its nonzero Smith entries are therefore units. Choose exact integral kernel bases, arranged as an $N\times r$ matrix $R_{\mathrm{ker}}$ of columns and an $r\times N$ matrix $L_{\mathrm{coker}}$ of rows, satisfying
\[
 \mathcal A^{(0)}R_{\mathrm{ker}}=0,\qquad
 L_{\mathrm{coker}}\mathcal A^{(0)}=0.
\]
Their reductions identify $\kappa^r$ with $\ker\overline{\mathcal A}$ and $\coker\overline{\mathcal A}$ with $\kappa^r$, respectively. In particular, $\overline{L_{\mathrm{coker}}}$ gives coordinates on the cokernel by annihilating $\im\overline{\mathcal A}$. Here $R_{\mathrm{ker}}$ is a basis matrix, whereas $\R$ denotes the coefficient ring.

Write
\[
 \mathcal A\equiv\mathcal A^{(0)}+p\mathcal A_1\pmod{p^2}.
\]
For $x=\overline{R_{\mathrm{ker}}}\,\xi$, lift $\xi\in\kappa^r$ to $\widetilde\xi\in\R^r$ and use $\widetilde x=R_{\mathrm{ker}}\widetilde\xi$. The exact kernel relation gives
\[
 \overline{p^{-1}\mathcal A R_{\mathrm{ker}}\widetilde\xi}
 =\overline{\mathcal A_1}\,\overline{R_{\mathrm{ker}}}\,\xi.
\]
Applying the cokernel coordinates therefore represents $\beta_1$ by
\begin{equation}\label{eq:first-bockstein-matrix}
 B_1=\overline{L_{\mathrm{coker}}}\,
     \overline{\mathcal A_1}\,
     \overline{R_{\mathrm{ker}}},\qquad
 \rk_\kappa B_1=\#\{i:n_i=1\}.
\end{equation}
All three factors are reduced modulo $p$, and their order matters. It is the exact integral kernel relation that removes the reference term before division by $p$.

\section[The BT1 rank and its complete enumeration]{The BT$_1$ rank and its complete enumeration}\label{sec:bt1}
The number $r$ of Witt factors turns out to be a purely combinatorial invariant: it depends only on $A[p]$, and it can be computed by reading signs around circles. This section proves both facts and then enumerates every case that can arise in dimensions four and five.

\subsection[Dependence on the BT1 module]{Dependence on the BT$_1$ module}\label{subsec:bt1-rank}
\begin{lemma}\label{lem:bt1}
The integer $r=\dim\U_A[p]$ depends only on the Dieudonn\'e module $M/pM$, in every characteristic.
\end{lemma}
\begin{proof}
The subspace $\im(V\bmod p)$ is intrinsic, so an isomorphism of BT$_1$ modules permits compatible normal bases. Once a normal decomposition has been fixed, $F,V\bmod p$ determine the first $g$ columns of $U$ and the last $g$ rows of $U^{-1}$. Two normal matrices with the same BT$_1$ therefore satisfy
\[
 U'=U\begin{pmatrix}I&C\\0&I\end{pmatrix}\pmod p.
\]
On the exterior square, this shear changes $TL$ columns by combinations of $TT$ columns; the changes in $LL$ columns vanish modulo $p$ after multiplication by $K_0$. The $-J$ terms in the $TT$ columns also vanish modulo $p$, so elementary column operations remove the change. Moving coefficients through $z$ applies $\sigma^{-1}$ and preserves invertibility. Thus the rank of~\eqref{eq:pencil} modulo $p$ is unchanged.
\end{proof}

Lemma~\ref{lem:bt1} concerns only the total number $r$ of Witt factors. The first Bockstein of Subsection~\ref{subsec:first-bockstein} uses the pencil modulo $p^2$ to count, among these $r$ factors, those of length exactly one. Thus the BT$_1$ module tells us how many factors there are, and the Bockstein begins to tell us how long they are; the lemma alone does not determine the full Witt partition.

\paragraph{Circular words, duality, and a convenient integral lift.}
Kraft's circular-word classification expresses every local-local BT$_1$ as a direct sum of primitive binary circular words containing both $F$ and $V$; see~\cite[Theorem 3.13]{GSY}. A word is primitive if it is not a repetition of a shorter word, and words differing by rotation are identified. A nonprimitive word obtained by repeating a primitive word $d$ times represents the direct sum of $d$ copies of its primitive-word module. In the contravariant convention, the \'etale and multiplicative summands are represented by the one-letter words $\word F$ and $\word V$, respectively.

The group-scheme convention needs care: in~\cite[Section 3.5]{GSY}, the word $w$ labels $G_w$ through its \emph{covariant} Dieudonn\'e module, whereas $M=H^1_{\cris}(A/W)$ is contravariant. Write $w^\vee$ for the word obtained by interchanging $F$ and $V$ in the same cyclic order, applying this operation to each direct summand. The contravariant module of $G_w$ is represented by $w^\vee$. The enumeration in Subsections~\ref{subsec:bt1-fourfold}--\ref{subsec:bt1-fivefold} and Appendix~\ref{app:bt1} retains the covariant group labels $w$. In the matrix and realization calculations, words instead describe the contravariant module $M/pM$: for the group label $w$, the computational word is $u=w^\vee$.

By Lemma~\ref{lem:bt1}, we may compute $r$ using any integral lift of the given contravariant BT$_1$ module. Choose a basis indexed by the positions in its module words $u$, and let $\pi$ be the successor permutation on each word. The monomial lift is given by
\[
 Fe_i=p^{\eps_i}e_{\pi(i)},\qquad
 Ve_{\pi(i)}=p^{1-\eps_i}e_i,\qquad
 \eps_i=\begin{cases}0,&\text{the letter at $i$ is $F$},\\
                      1,&\text{the letter at $i$ is $V$}.
       \end{cases}
\]
Modulo $p$, an $F$ letter gives a nonzero forward $F$ arrow, and a $V$ letter gives a nonzero backward $V$ arrow. Thus this lift has the required BT$_1$ module. Its Newton polygon and higher Smith exponents may differ from those of the original lattice; what the lemma guarantees is the equality of $r$, and that is all we ask of it.

To check the conversion of conventions, use the dual actions
\[
 (F^\vee\phi)(x)=\sigma\bigl(\phi(Vx)\bigr),\qquad
 (V^\vee\phi)(x)=\sigma^{-1}\bigl(\phi(Fx)\bigr).
\]
For the displayed monomial lift, the dual basis satisfies
\[
 F^\vee e_i^*=p^{1-\eps_i}e_{\pi(i)}^*,\qquad
 V^\vee e_{\pi(i)}^*=p^{\eps_i}e_i^*.
\]
Thus duality keeps $\pi$ and replaces $\eps_i$ by $1-\eps_i$, which interchanges the letters without reversing their cyclic order. Words are still considered up to rotation and permutation of direct summands. For example, $\word{FFVFVV}^\vee$ is cyclically equivalent to $\word{FFVVFV}$; a balanced word need not be self-dual.

\begin{proposition}[Circular-word formula for the number of Witt factors]\label{prop:rankrule}
Let $A$ be an abelian variety over an algebraically closed field $k$ of characteristic $p>0$, let $M=H^1_{\cris}(A/W(k))$ be its contravariant Dieudonn\'e module, and let $\U_A$ be its connected unipotent Brauer group. Put $r=\dim\U_A[p]$, equivalently the number of factors in the Witt-vector isogeny type of $\U_A$.

Choose a circular-word decomposition of $M/pM$, allowing the one-letter words $\word F$ and $\word V$. Let $I$ be the disjoint union of all word positions, let $\pi:I\to I$ send each position to its successor in the same word, and put $\eps_i=0$ for an $F$ letter and $\eps_i=1$ for a $V$ letter. Explicitly, the word basis satisfies
\[
 F\overline e_i=(1-\eps_i)\overline e_{\pi(i)},\qquad
 V\overline e_{\pi(i)}=\eps_i\overline e_i.
\]
Let $\Omega$ be the set of orbits of the two-element subsets of $I$ under
\[
 \{i,j\}\longmapsto\{\pi(i),\pi(j)\}.
\]
Pairs with positions in different word summands are included. On each orbit $\mathcal O$, read the weights
\[
 w_{\{i,j\}}=\eps_i+\eps_j-1\in\{-1,0,1\}
\]
in successor order and delete all zero weights. Let $c(\mathcal O)$ be the number of adjacent $(-1,+1)$ pairs in the remaining cyclic sequence, including the last-to-first pair. Set $c(\mathcal O)=0$ if the sequence is empty; a sequence containing only one sign also contributes zero. Then
\begin{equation}\label{eq:rankrule}
 \begin{aligned}
 r&=\sum_{\mathcal O\in\Omega}c(\mathcal O)\\
  &=\sum_{\text{unordered-pair orbits}}
 \#\{\text{cyclic $-\!\to\!+$ transitions after deleting zeros}\}.
 \end{aligned}
\end{equation}
The formula holds in every positive characteristic, including $p=2$, and requires no polarization. The count is unchanged if all $F$ and $V$ letters are interchanged, so it can also be computed directly from covariant group labels.
\end{proposition}
\begin{proof}
By Lemma~\ref{lem:bt1}, we may replace $M$ by the monomial integral lift with basis $e_i$ and operators
\[
 Fe_i=p^{\eps_i}e_{\pi(i)},\qquad
 Ve_{\pi(i)}=p^{1-\eps_i}e_i.
\]
Set $E=\bigwedge^2M$, $T=p^{-1}\bigwedge^2F$, and $E^1=\{x\in E:T(x)\in E\}$. By the crystalline pencil description in Section~\ref{sec:classification-invariants}, $r$ is the corank of the pencil for $T-1:E^1\to E$ modulo $p$, computed over the skew field $\kappa=k(z;\sigma)$, where $\sigma(a)=a^p$ and $za=\sigma(a)z$.

\paragraph{The residue pencil on an unordered-pair orbit.}
We decompose this pencil into independent blocks. The basis vectors of $E$ are $e_i\wedge e_j$ with $i<j$, after choosing an ordering of $I$. Thus an exterior-square coordinate is indexed by the unordered pair $\{i,j\}$: reversing the order gives the same coordinate with a minus sign, rather than a new coordinate.

The successor permutation acts on these pairs by
\[
 \{i,j\}\longmapsto\{\pi(i),\pi(j)\}.
\]
Repeated application partitions the set of pairs into disjoint cyclic orbits. Pairs whose two positions belong to different word summands are included; these account for the mixed tensor terms in the exterior square of a direct sum.

Fix an orbit $P_0,\ldots,P_{m-1}$ in cyclic order, with indices taken modulo $m$. For $P_t=\{i,j\}$, put $b_t=e_i\wedge e_j$ with $i<j$. Let $\eta_t\in\{1,-1\}$ be the sign needed to put the successor wedge in increasing order, so that
\[
 e_{\pi(i)}\wedge e_{\pi(j)}=\eta_t b_{t+1}.
\]
The monomial formula for $F$ gives
\[
 (\bigwedge^2F)(b_t)
 =p^{\eps_i+\eps_j}e_{\pi(i)}\wedge e_{\pi(j)},
 \qquad
 T(b_t)=\eta_t p^{w_t}b_{t+1},\qquad
 w_t=\eps_i+\eps_j-1.
\]
Thus $w_t$ is the $p$-valuation of the successor coefficient of $T=p^{-1}\bigwedge^2F$. The three possibilities are
\[
 \begin{array}{c|c|c}
 \text{letters at $i,j$}&w_t&\text{successor coefficient of $T$}\\\hline
 F,F&-1&\eta_t p^{-1}\\
 F,V\text{ or }V,F&0&\eta_t\\
 V,V&1&\eta_t p
 \end{array}.
\]
Both $T$ and the identity preserve the $K$-span of each pair orbit. Consequently each orbit gives a separate square block of the pencil for $T-1$, and the total corank is the sum of the block coranks.

To write this block, we must distinguish the basis of the Nygaard domain
\[
 E^1=\{x\in E:T(x)\in E\}
\]
from the basis of the target $E$. If $w_t=-1$, then $T(b_t)$ has a denominator $p$, which is removed by replacing $b_t$ with $pb_t$ in the domain. If $w_t=0$ or $1$, then $T(b_t)$ is already integral. More precisely, for $x=\sum_t a_tb_t$ on this orbit,
\[
 T(x)=\sum_t\sigma(a_t)\eta_t p^{w_t}b_{t+1}.
\]
The successor coordinates are distinct, so their denominators cannot cancel. Since $\sigma$ preserves $p$-adic valuation, integrality is equivalent to $\vp(a_t)+w_t\ge0$ for every $t$. The Nygaard domain on this orbit therefore has basis
\[
 d_t=p^{\max(-w_t,0)}b_t
 =\begin{cases}pb_t,&w_t=-1,\\ b_t,&w_t=0\text{ or }1,\end{cases}
\]
whereas the target retains the basis $b_t$.

In the Ore-matrix presentation, the variable $z$ records the Frobenius action, with $za=\sigma(a)z$. Thus the term from $T$ carries a factor $z$, while the term from minus the inclusion $E^1\hookrightarrow E$ does not. With columns indexed by the $d_t$ and rows by the $b_t$, the $t$th pencil column is
\[
 \mathbf c_t
 =b_{t+1}\bigl(\eta_t p^{\max(w_t,0)}z\bigr)
  -b_t p^{\max(-w_t,0)}.
\]
Indeed, the successor exponent is $w_t+\max(-w_t,0)=\max(w_t,0)$, and the diagonal coefficient is the negative of the factor used to embed $d_t$ in $E$. The coefficients are written on the right of the row basis vectors, in accordance with the right-module convention.

Reducing this integral column modulo $p$ gives the residue pencil:
\[
 \overline{\mathbf c_t}=
 \begin{cases}
 \overline b_{t+1}(\eta_t z),&w_t=-1,\\
 \overline b_{t+1}(\eta_t z)-\overline b_t,&w_t=0,\\
 -\overline b_t,&w_t=1.
 \end{cases}
\]
For a negative weight $w_t=-1$, the diagonal term is divisible by $p$ and only the successor term survives. For a positive weight $w_t=1$, the successor term is divisible by $p$ and only the diagonal term survives. For a zero weight, both terms survive. The rank is computed over $\kappa=k(z;\sigma)$, retaining $z$ as the formal Ore variable. This sparse column description is the input to the elimination below.

\paragraph{Removing zero weights and counting the corank.}
The weights below are the orbit weights $w_t$ just defined. Suppose first that at least one $w_t$ is nonzero. A zero-weight column has the unit diagonal coefficient $-1$; in the cokernel it identifies its row generator with a unit multiple of the successor generator. Eliminating this column and its diagonal row preserves the corank. Repeating this operation contracts every chain of zero weights. The surviving cyclic sequence consists only of $-$ and $+$ signs, and every remaining column has a single nonzero entry, with unit coefficient: a $-$ column targets the next surviving row, whereas a $+$ column targets its own row.

The bookkeeping is now simple. A surviving row is targeted twice when its preceding sign is $-$ and its own sign is $+$, not targeted at all when these signs are $+,-$, and targeted once when they agree. The rank equals the number of distinct targeted rows. On a cyclic sequence the numbers of $-\!\to\!+$ and $+\!\to\!-$ transitions coincide, so the corank is the number of $-\!\to\!+$ transitions. A sequence containing only one sign has full rank and contributes zero.

If all $m$ weights are zero, eliminating $m-1$ unit pivots instead leaves the single entry
\[
 (\eta_0\cdots\eta_{m-1})z^m-1.
\]
Its two Laurent degrees are distinct, so it is nonzero and hence invertible in $\kappa$. Thus an all-zero orbit also contributes zero. Summing the block coranks proves~\eqref{eq:rankrule}. All coefficients used in the elimination are units $\pm z^a$, and the all-zero calculation remains nonzero in characteristic two. Hence the rule has no exceptional primes.

Finally, interchanging $F$ and $V$ preserves the successor permutation and replaces every weight by its negative. It exchanges cyclic $-\!\to\!+$ and $+\!\to\!-$ transitions, whose numbers agree on each orbit. This proves the assertion about covariant labels.
\end{proof}

The $a$-number is the number of cyclic $VF$ boundaries, summed over the words; interchanging letters preserves this number as well. Together with Proposition~\ref{prop:rankrule}, this shows that the tabulated $(a,r)$ can be computed from either a covariant group label $w$ or its contravariant dual word $w^\vee$. This argument concerns $(a,r)$ only; it does not identify the higher Bocksteins or the full Witt partitions of dual lifts.

For example, for the word $\word{FFVV}$, label the positions $0,1,2,3$. The adjacent-pair orbit is
\[
 \{0,1\}\longrightarrow\{1,2\}\longrightarrow\{2,3\}
 \longrightarrow\{0,3\}\longrightarrow\{0,1\}.
\]
Its weights are $(-,0,+,0)$, which reduce to $(-,+)$ and give one cyclic $-\!\to\!+$ transition. The other orbit, $\{0,2\}\leftrightarrow\{1,3\}$, has only zero weights. Thus this BT$_1$ has $r=1$.

\subsection{The twenty fourfold types}\label{subsec:bt1-fourfold}
At height eight, the possible word-length partitions are
\[
8,\ 6+2,\ 5+3,\ 4+4,\ 4+2+2,\ 3+3+2,\ 2+2+2+2.
\]
With four $F$'s and four $V$'s, these yield respectively $8,3,4,2,1,1,1$ types. The enumeration procedure is described in Appendix~\ref{app:bt1}. The full list appears in Table~\ref{tab:bt1-fourfold}, and its rank distribution is
\[
\begin{array}{c|rrrr}r&3&4&5&6\\\hline\text{number of types}&2&10&2&6\end{array}.
\]
The only $r=3$ types are $\word{FFFFVVVV}$ and $\word{FFFV}\oplus\word{FVVV}$. The first has $a=1$. The second is the $p$-kernel of the minimal $p$-divisible group with slopes $1/4,3/4$; by Oort's minimality theorem~\cite[Theorem 1.2]{Oort}, this BT$_1$ determines its full $p$-divisible group, and so it has no supersingular lift.

\begingroup
\small
\setlength{\tabcolsep}{3pt}
\renewcommand{\arraystretch}{0.96}
\setlength{\LTpre}{4pt}
\setlength{\LTpost}{4pt}
\Needspace{14\baselineskip}
\begin{longtable}{@{}r p{.35\textwidth} c c@{\hspace{1.5em}}r p{.35\textwidth} c c@{}}
\caption{The twenty local-local BT$_1$ types in dimension four.}\label{tab:bt1-fourfold}\\
\toprule
No.&Covariant words&$a$&$r$&No.&Covariant words&$a$&$r$\\
\midrule\endfirsthead
\caption[]{The twenty local-local BT$_1$ types in dimension four (continued).}\\
\toprule
No.&Covariant words&$a$&$r$&No.&Covariant words&$a$&$r$\\
\midrule\endhead
1&$\word{FV}\oplus\word{FV}\oplus\word{FV}\oplus\word{FV}$&4&6&11&$\word{FFFV}\oplus\word{FVVV}$&2&3\\
2&$\word{FV}\oplus\word{FV}\oplus\word{FFVV}$&3&6&12&$\word{FFVV}\oplus\word{FFVV}$&2&5\\
3&$\word{FV}\oplus\word{FFV}\oplus\word{FVV}$&3&4&13&$\word{FFFFVVVV}$&1&3\\
4&$\word{FV}\oplus\word{FFFVVV}$&2&4&14&$\word{FFFVFVVV}$&2&4\\
5&$\word{FV}\oplus\word{FFVFVV}$&3&6&15&$\word{FFFVVFVV}$&2&4\\
6&$\word{FV}\oplus\word{FFVVFV}$&3&6&16&$\word{FFFVVVFV}$&2&4\\
7&$\word{FFV}\oplus\word{FFVVV}$&2&4&17&$\word{FFVFFVVV}$&2&4\\
8&$\word{FFV}\oplus\word{FVFVV}$&3&4&18&$\word{FFVFVFVV}$&3&6\\
9&$\word{FVV}\oplus\word{FFFVV}$&2&4&19&$\word{FFVFVVFV}$&3&5\\
10&$\word{FVV}\oplus\word{FFVFV}$&3&4&20&$\word{FFVVFVFV}$&3&6\\
\bottomrule
\end{longtable}
\endgroup

\subsection{The seventy fivefold types}\label{subsec:bt1-fivefold}
Enumerating primitive mixed circular-word multisets with five $F$'s and five $V$'s gives exactly seventy types. Formula~\eqref{eq:rankrule} yields
\[
\begin{array}{c|rrrrrrr}r&4&5&6&7&8&9&10\\\hline
\text{number of types}&2&16&2&32&2&8&8\end{array}.
\]
The $r=4$ types are $\word{FFFFFVVVVV}$, with $a=1$, and the minimal slope pair $\word{FFFFV}\oplus\word{FVVVV}$. The $r=6$ types are
\[
 \word{FFFVV}\oplus\word{FFVVV}\quad(a=2),\qquad
 \word{FFFVFVVVFV}\quad(a=3).
\]
The $r=8$ types are
\[
 \word{FFVFFVVFVV}\quad(a=3),\qquad
 \word{FFVFV}\oplus\word{FVFVV}\quad(a=4).
\]
The latter is the minimal slope pair $2/5,3/5$ and, by Oort's theorem again, has no supersingular lift. Table~\ref{tab:bt1-fivefold} lists all seventy ambient BT$_1$ possibilities. The enumeration makes no claim that every type occurs in every Newton stratum, or on a principally polarized abelian variety.

\begingroup
\small
\setlength{\tabcolsep}{3pt}
\renewcommand{\arraystretch}{0.96}
\setlength{\LTpre}{4pt}
\setlength{\LTpost}{4pt}
\Needspace{42\baselineskip}
\begin{longtable}{@{}r p{.35\textwidth} c c@{\hspace{1.5em}}r p{.35\textwidth} c c@{}}
\caption{The seventy local-local BT$_1$ types in dimension five.}\label{tab:bt1-fivefold}\\
\toprule
No.&Covariant words&$a$&$r$&No.&Covariant words&$a$&$r$\\
\midrule\endfirsthead
\caption[]{The seventy local-local BT$_1$ types in dimension five (continued).}\\
\toprule
No.&Covariant words&$a$&$r$&No.&Covariant words&$a$&$r$\\
\midrule\endhead
1&$\word{FV}\oplus\word{FV}\oplus\word{FV}\oplus\word{FV}\oplus\word{FV}$&5&10&36&$\word{FFVV}\oplus\word{FFFVVV}$&2&7\\
2&$\word{FV}\oplus\word{FV}\oplus\word{FV}\oplus\word{FFVV}$&4&10&37&$\word{FFVV}\oplus\word{FFVFVV}$&3&9\\
3&$\word{FV}\oplus\word{FV}\oplus\word{FFV}\oplus\word{FVV}$&4&7&38&$\word{FFVV}\oplus\word{FFVVFV}$&3&9\\
4&$\word{FV}\oplus\word{FV}\oplus\word{FFFVVV}$&3&7&39&$\word{FVVV}\oplus\word{FFFFVV}$&2&5\\
5&$\word{FV}\oplus\word{FV}\oplus\word{FFVFVV}$&4&10&40&$\word{FVVV}\oplus\word{FFFVFV}$&3&5\\
6&$\word{FV}\oplus\word{FV}\oplus\word{FFVVFV}$&4&10&41&$\word{FFFFV}\oplus\word{FVVVV}$&2&4\\
7&$\word{FV}\oplus\word{FFV}\oplus\word{FFVVV}$&3&7&42&$\word{FFFVV}\oplus\word{FFVVV}$&2&6\\
8&$\word{FV}\oplus\word{FFV}\oplus\word{FVFVV}$&4&7&43&$\word{FFFVV}\oplus\word{FVFVV}$&3&7\\
9&$\word{FV}\oplus\word{FVV}\oplus\word{FFFVV}$&3&7&44&$\word{FFVFV}\oplus\word{FFVVV}$&3&7\\
10&$\word{FV}\oplus\word{FVV}\oplus\word{FFVFV}$&4&7&45&$\word{FFVFV}\oplus\word{FVFVV}$&4&8\\
11&$\word{FV}\oplus\word{FFFV}\oplus\word{FVVV}$&3&5&46&$\word{FFFFFVVVVV}$&1&4\\
12&$\word{FV}\oplus\word{FFVV}\oplus\word{FFVV}$&3&9&47&$\word{FFFFVFVVVV}$&2&5\\
13&$\word{FV}\oplus\word{FFFFVVVV}$&2&5&48&$\word{FFFFVVFVVV}$&2&5\\
14&$\word{FV}\oplus\word{FFFVFVVV}$&3&7&49&$\word{FFFFVVVFVV}$&2&5\\
15&$\word{FV}\oplus\word{FFFVVFVV}$&3&7&50&$\word{FFFFVVVVFV}$&2&5\\
16&$\word{FV}\oplus\word{FFFVVVFV}$&3&7&51&$\word{FFFVFFVVVV}$&2&5\\
17&$\word{FV}\oplus\word{FFVFFVVV}$&3&7&52&$\word{FFFVFVFVVV}$&3&7\\
18&$\word{FV}\oplus\word{FFVFVFVV}$&4&10&53&$\word{FFFVFVVFVV}$&3&7\\
19&$\word{FV}\oplus\word{FFVFVVFV}$&4&9&54&$\word{FFFVFVVVFV}$&3&6\\
20&$\word{FV}\oplus\word{FFVVFVFV}$&4&10&55&$\word{FFFVVFFVVV}$&2&7\\
21&$\word{FFV}\oplus\word{FFV}\oplus\word{FVVV}$&3&5&56&$\word{FFFVVFVFVV}$&3&7\\
22&$\word{FFV}\oplus\word{FVV}\oplus\word{FFVV}$&3&7&57&$\word{FFFVVFVVFV}$&3&7\\
23&$\word{FFV}\oplus\word{FFFVVVV}$&2&5&58&$\word{FFFVVVFFVV}$&2&7\\
24&$\word{FFV}\oplus\word{FFVFVVV}$&3&7&59&$\word{FFFVVVFVFV}$&3&7\\
25&$\word{FFV}\oplus\word{FFVVFVV}$&3&7&60&$\word{FFFVVVVFFV}$&2&5\\
26&$\word{FFV}\oplus\word{FFVVVFV}$&3&7&61&$\word{FFVFFVFVVV}$&3&7\\
27&$\word{FFV}\oplus\word{FVFVFVV}$&4&7&62&$\word{FFVFFVVFVV}$&3&8\\
28&$\word{FVV}\oplus\word{FVV}\oplus\word{FFFV}$&3&5&63&$\word{FFVFFVVVFV}$&3&7\\
29&$\word{FVV}\oplus\word{FFFFVVV}$&2&5&64&$\word{FFVFVFFVVV}$&3&7\\
30&$\word{FVV}\oplus\word{FFFVFVV}$&3&7&65&$\word{FFVFVFVFVV}$&4&10\\
31&$\word{FVV}\oplus\word{FFFVVFV}$&3&7&66&$\word{FFVFVFVVFV}$&4&9\\
32&$\word{FVV}\oplus\word{FFVFFVV}$&3&7&67&$\word{FFVFVVFFVV}$&3&9\\
33&$\word{FVV}\oplus\word{FFVFVFV}$&4&7&68&$\word{FFVFVVFVFV}$&4&9\\
34&$\word{FFFV}\oplus\word{FFVVVV}$&2&5&69&$\word{FFVVFFVVFV}$&3&9\\
35&$\word{FFFV}\oplus\word{FVFVVV}$&3&5&70&$\word{FFVVFVFVFV}$&4&10\\
\bottomrule
\end{longtable}
\endgroup

\section{Superspecial envelopes and exponent bounds}\label{sec:envelopes}
A supersingular Dieudonn\'e module sits inside a smallest superspecial one, its envelope, and the depth of the module inside its envelope bounds the exponent of its unipotent Brauer group. The superspecial-envelope method and its exponent consequences, valid in all characteristics, are developed in~\cite[Section 3.3]{GSY} and~\cite[Lemma 5.22, Theorem 5.24]{Zhang}; we include the bounds, with proofs, in the form needed for the classification.
Let $M$ be supersingular, let $S$ be its minimal superspecial envelope, and let $n$ be the least integer such that $F^nS\subset M$. The envelope filtration of~\cite[Section 3.3]{GSY} has layer dimensions
\[
 s_i=\dim_k\bigl((M\cap F^iS)/(M\cap F^{i+1}S)\bigr),\qquad 0\le i\le n,
\]
which satisfy
\[
 1\le s_0<s_1<\cdots<s_n=g,\qquad n\le g-a.
\]
We use superspecial coordinates $S=E_0\oplus D_0$ with $Fe_i=Ve_i=f_i$ and $Ff_i=Vf_i=pe_i$, with the respective $\sigma$ and $\sigma^{-1}$ twists on coefficients. Consecutive quotients in the chain $M+F^iS$ are killed by $F,V$. Consequently~\cite[Proposition 2.7(i)]{GSY} gives
\begin{equation}\label{eq:kernel}
 p^n\ker(\U_M\longrightarrow\U_S)=0,\qquad p^{n+1}\U_M=0.
\end{equation}

\begin{lemma}\label{lem:envelope}
If $s_0=1$, or if $n\ge1$ and $s_{n-1}=g-1$, then $p^n\U_M=0$.
\end{lemma}
\begin{proof}
Put $E=\bigwedge^2M$, $T=p^{-1}\bigwedge^2F$, and $E^1=\{x\in E:T(x)\in E\}$, so that $\U_M=E/(T-1)E^1$. We shall use the following observation: if $T$ is a $\sigma$-linear automorphism of a finite free $W$-lattice $L$, then $(T-1)L=L$. Indeed, Lang's theorem gives surjectivity modulo $p$, and successive corrections modulo higher powers of $p$ converge to a solution in the $p$-adically complete lattice $L$.

Suppose first that $s_0=1$. Since $FS=pE_0\oplus D_0$, the Nygaard lattice of $\bigwedge^2S$ is
\[
 N=p\bigwedge^2E_0\oplus(E_0\wedge D_0)\oplus\bigwedge^2D_0
  =S\wedge FS.
\]
The operator $T$ interchanges the first and third summands and preserves the middle one, so $T(N)=N$. The observation above therefore gives
\[
 \U_S\cong\bigwedge^2S/N\cong\bigwedge^2_k(S/FS).
\]
Under this identification, the map $\U_M\to\U_S$ is induced by $M\to S/FS$. The image of $M$ in $S/FS$ has dimension $s_0=1$, and a line has zero exterior square. Thus $\U_M\to\U_S$ is the zero map, and the kernel bound in~\eqref{eq:kernel} yields $p^n\U_M=0$.

Now suppose that $n\ge1$ and $s_{n-1}=g-1$. We will find a $T$-stable lattice inside $E$ that contains $p^nE$. Consider
\[
 L_n=p^n\bigwedge^2E_0\oplus p^n(E_0\wedge D_0)
       \oplus p^{n-1}\bigwedge^2D_0.
\]
Again, $T$ interchanges the first and third summands and preserves the middle one, so it is bijective on $L_n$. We claim that $L_n\subset E$. The key point is the elementary fact that a corank-one direct summand $H\subset Q$ satisfies $H\wedge Q=\bigwedge^2Q$, since $Q/H$ is free of rank one.

If $n=2m$, then
\[
 F^{n-1}S=p^mE_0\oplus p^{m-1}D_0,\qquad F^nS=p^mS\subset M.
\]
Lift a basis of $(M\cap F^{n-1}S)/F^nS$ and subtract its $p^mE_0$ components, which already lie in $M$. This gives $p^{m-1}H\subset M$ for a rank-$(g-1)$ submodule $H\subset D_0$. Its generators have independent reductions modulo $p$, so $H$ is a direct summand. Hence
\[
 (p^{m-1}H)\wedge(p^mD_0)=p^{n-1}\bigwedge^2D_0\subset E.
\]
The other two summands of $L_n$ lie in $E$ because $p^mS\subset M$.

If $n=2m+1$, then
\[
 F^{n-1}S=p^mS,\qquad F^nS=p^{m+1}E_0\oplus p^mD_0\subset M.
\]
Subtracting the $p^mD_0$ components from lifts of the same layer gives $p^mH\subset M$ for a rank-$(g-1)$ direct summand $H\subset E_0$. Thus
\[
 (p^mH)\wedge(p^{m+1}E_0)=p^n\bigwedge^2E_0\subset E,
\]
and the other two summands of $L_n$ lie in $\bigwedge^2(F^nS)\subset E$.

We have proved $L_n\subset E$ in both cases. Since $M\subset S$, we also have $p^nE\subset p^n\bigwedge^2S\subset L_n$. Moreover, $T(L_n)=L_n\subset E$ implies $L_n\subset E^1$. Applying the initial observation to $L_n$ now gives
\[
 p^nE\subset L_n=(T-1)L_n\subset(T-1)E^1,
\]
which proves $p^n\U_M=0$.
\end{proof}

\begin{theorem}\label{thm:exponent}
If $g\ge3$, $A$ is supersingular, and $a(A)\ge2$, then $p^{g-2}\U_A=0$. The bound is attained for every $g\ge3$ and every prime $p$.
\end{theorem}
\begin{proof}
For $n\le g-3$, use~\eqref{eq:kernel}. Otherwise $n\le g-a\le g-2$ forces $n=g-2$ and $a=2$. Strict increase gives $s_0\le2$. If $s_0=1$, use Lemma~\ref{lem:envelope}; if $s_0=2$, every increment equals one and $s_{n-1}=g-1$, so the same lemma applies.

For sharpness, take the product of a supersingular $(g-1)$-fold $C_{g-1}$ with $a=1$ and a supersingular elliptic curve. Its $a$-number is two, and $\U_{C_{g-1}}$ is a direct factor of its unipotent Brauer group. Theorem~\ref{thm:staircase} gives exponent $g-2$ on this factor, attaining the bound. This uses only the direct factor; the mixed tensor contribution is not discarded, merely not needed.
\end{proof}

\section{Exhaustion in dimension four}\label{sec:fourfold-proof}
With these tools in hand, dimension four yields quickly. For $f=0$, formula~\eqref{eq:rankrule} gives $r\ge3$ (Table~\ref{tab:bt1-fourfold}). In the quarter-slope case, $D=3$, so the only partition is $[1^3]$. In the mixed one-third and one-half case, $D=4$, leaving $[1^2,2]$ and $[1^4]$. In the supersingular case, $D=6$. If $r=3$, minimality excludes the other BT$_1$, so $a=1$ and Theorem~\ref{thm:staircase} gives $[1,2,3]$. If $r\ge4$, then $a\ge2$, and Theorem~\ref{thm:exponent} gives $e\le2$. For $r=4,5,6$, this forces respectively
\[
[1^2,2^2],\qquad[1^4,2],\qquad[1^6].
\]

The local-local summands of smaller dimension, which arise after ordinary reduction, are likewise handled in every characteristic. Dimension one has $D=0$, and dimension two has $D=1$, hence partition $[1]$. In dimension three the six word multisets are
\[
 (\word{FV})^3,\quad \word{FV}\oplus\word{FFVV},\quad
 \word{FFV}\oplus\word{FVV},\quad \word{FFFVVV},\quad
 \word{FFVFVV},\quad \word{FFVVFV},
\]
with ranks $3,3,2,2,3,3$. The one-third polygon has $D=2$, forcing $[1^2]$. In the supersingular case, the staircase theorem treats $a=1$; if $a\ge2$, Theorem~\ref{thm:exponent} gives $p\U_A=0$ and partition $[1^3]$. This proves exhaustion for fourfolds without appeal to any low-dimensional classification valid only in odd characteristic; existence is established in Section~\ref{sec:realization}.

In dimension four, therefore, the Newton polygon and $A[p]$ together determine the partition. The $a$-number alone does not: the two supersingular partitions $[1^2,2^2]$ and $[1^4,2]$ both have realizations with $a=2$.

\section[Fivefolds of a-number one]{Fivefolds of $a$-number one}\label{sec:fivefold-cyclic}
\subsection{Cyclic normal form and the exact four-by-four Bockstein}
When $a=1$ the Dieudonn\'e module is cyclic, a single relation carries all of its information, and the first Bockstein can be written down exactly. By~\cite[Lemmas 5.7--5.8]{LNV}, an $a=1$ module admits a cyclic relation
\[
 F^5+\sum_{i=1}^4a_iF^i+c+\sum_{i=1}^4b_iV^i+V^5,
 \qquad a_i,b_i,c\in pW.
\]
As in Subsection~\ref{sc:sec:1}, the endpoint unit is normalized by solving a multiplicative Frobenius equation over the algebraically closed field. Use the basis $e_j=F^jv$ for $0\le j<5$ and $e_{10-i}=-V^iv$ for $1\le i\le5$. Writing $F=G\sigma$, all columns are successor shifts except
\[
 Ge_4=e_5-\sum a_ie_i-ce_0+\sum b_ie_{10-i},\qquad Ge_9=-pe_0.
\]
Set $\alpha_i=\overline{a_i/p}$, $\beta_i=\overline{b_i/p}$, $\gamma=\overline{c/p}$, and $x^{[t]}=\sigma^t(x)$. In the forty-five lexicographically ordered exterior-square coordinates, $\mathcal A_0=\overline{\mathcal A}$ has rank forty-one. Left and right kernel bases are as follows. Coordinates are numbered from zero; omitted entries vanish.
\[
\begin{array}{c|l}
L_1&(0,z^{-1}),(8,1)\\
L_2&(1,z^{-1}),(7,z),(16,1)\\
L_3&(2,z^{-1}),(6,z^2),(15,z),(23,1)\\
L_4&(3,z^{-1}),(5,z^3),(14,z^2),(22,z),(29,1)\\\hline
R_1&(24,z^{-2}),(30,z^{-1}),(35,1)\\
R_2&(18,z^{-3}),(25,z^{-2}),(31,z^{-1}),(36,1)\\
R_3&(11,z^{-4}),(19,z^{-3}),(26,z^{-2}),(32,z^{-1}),(37,1)\\
R_4&(3,z^{-5}),(12,z^{-4}),(20,z^{-3}),(27,z^{-2}),(33,z^{-1}),(38,1)
\end{array}
\]
Direct substitution gives $L\mathcal A_0=0=\mathcal A_0R$. Deleting rows $8,16,23,29$ and columns $35,36,37,38$ leaves a forty-one-by-forty-one minor equal to $z^{24}(z^5-1)$, nonzero in every residue division ring. Its coefficients commute, so this determinant calculation is legitimate, and it proves that the kernel bases are complete.

Put $q_j=\gamma^{[-1]}z^{j-5}-\gamma^{[j]}z^j$ for $0\le j\le3$. The exact first Bockstein is
\begin{equation}\label{eq:cyclicB}
\begingroup\setlength{\arraycolsep}{3pt}
B_1=\begin{pmatrix}
0&0&0&q_0\\
0&0&q_1&-\alpha_1+\beta_1z^{-4}\\
0&q_2&-\alpha_1^{[1]}z+\beta_1z^{-3}&-\alpha_2+\beta_2^{[1]}z^{-3}\\
q_3&-\alpha_1^{[2]}z^2+\beta_1z^{-2}&-\alpha_2^{[1]}z+\beta_2^{[1]}z^{-2}
&z^4-z^{-6}-\alpha_3+\beta_3^{[2]}z^{-2}
\end{pmatrix}.
\endgroup
\end{equation}
This is an identity in the Ore ring: for example, $z^uxz^v=\sigma^u(x)z^{u+v}$. The coefficients must not be specialized to Frobenius-fixed elements beforehand: the twists are part of the answer.

\subsection{Recovering the five partitions from the Newton boundary}
The rank of $B_1$ drops by one each time the next layer of coefficients vanishes. If $\gamma\ne0$, the four anti-diagonal entries have nonzero terms of different Laurent degrees, and $\rk B_1=4$. If $\gamma=0$ but $(\alpha_1,\beta_1)\ne(0,0)$, the rank is three. If in addition $\alpha_1=\beta_1=0$ but $(\alpha_2,\beta_2)\ne(0,0)$, it is two. If all these coefficients vanish, it is one: the term $z^4-z^{-6}$ in the last entry cannot cancel against terms of degrees $0,-2$.

The cyclic Newton coordinates, besides the endpoints, are
\[
 (5-i,\vv(a_i)),\qquad (5,\vv(c)),\qquad (5+i,i+\vv(b_i)).
\]
Every vertex must be attained by the corresponding coefficient, and all other coefficients lie on or above the polygon. The first three rank cases correspond, respectively, to the one-fifth polygon, to the polygon with slopes one-quarter and one-half, and to the polygon with slope one-third and two pairs of slope one-half; the final case corresponds to the two-fifths or the supersingular polygon. With $r=4$, the values $D=4,5,7,8$ and the numbers $4,3,2,1$ of length-one factors uniquely force
\[
 [1^4],\qquad[1^3,2],\qquad[1^2,2,3],\qquad[1,2^2,3].
\]
The supersingular case is $[1,2,3,4]$ by Theorem~\ref{thm:staircase}.

\section[A uniform rank gap for fivefolds with r=5]{A uniform rank gap for fivefolds with $r=5$}\label{sec:rank-five}
\subsection{Normalization of arbitrary integral lifts}
Here and in the subsequent coordinate and realization calculations, including Appendix~\ref{app:r5}, the displayed words are contravariant module words $u$, as in Subsection~\ref{subsec:bt1-rank}. The corresponding group has covariant label $u^\vee$, up to rotation and permutation of summands. The displayed word order fixes all parameter indices; passing to a canonical group label does not reorder these coordinates.

Fix the monomial normal matrix $P$ associated with such a module word. Equality of both $F$ and $V$ modulo $p$ implies
\[
 U=P\begin{pmatrix}I&C\\0&I\end{pmatrix}\pmod p.
\]
Let $D_0=\diag(I,p)$. Take $B=I+pY$, allowing only the upper-right block of $Y$ to be nonzero and choosing $\sigma(Y_{12})=-C$. This change of basis preserves $VM$, and the transformation
\[
 U\longmapsto B^{-1}UD_0\sigma(B)D_0^{-1}
\]
removes the shear modulo $p$. Thus every integral lift has the exact form $U=(I+pX)P$ for an integral matrix $X$. Allowing $X$ to be arbitrary gives a parameter family containing all actual lifts, and this suffices for exclusions that are uniform in the lift. The expression $D_0=\diag(I,p)$ uses $T_0,L_0$ block order. In all circular-word coordinate tables below, the basis is instead in concatenated-word order, and the same diagonal is written
\[
 D_0=\diag(p^{\eps_0},\ldots,p^{\eps_9}).
\]
The permutation matrix $P$ and all parameter indices are in that word order.

Unless an explicit basis is displayed, every numbered Bockstein row, column, and matching below uses the following convention. Order exterior-square coordinates lexicographically. Compute the right nullspace of the monomial residue matrix over $\mathbf Q(z)$ by reduced row-echelon form, with free coordinates in increasing order; set each selected free coordinate to $1$ and all other free coordinates to $0$. Apply the same convention to the transpose for the left kernel. The resulting vectors are integral Laurent vectors. The graph calculation verifies their kernel identities and completeness in every characteristic; the use of $\mathbf Q(z)$ here fixes an ordering and normalization, rather than imposing a characteristic-zero hypothesis.

Let $J_0=\overline J$, and define
$X^{[2]}(v\wedge w)=Xv\wedge w+v\wedge Xw$. The first Bockstein satisfies
\begin{equation}\label{eq:universalB}
 B_1=B_{1,\mathrm{mono}}+LX^{[2]}J_0R.
\end{equation}
Indeed, $\bigwedge^2(I+pX)=I+pX^{[2]}\pmod{p^2}$; the quadratic term vanishes modulo $p^2$ also at $p=2$. Between two exterior-square coordinates with no common index, the coefficient of $X^{[2]}$ is zero. The result is a finite, explicit account of every Laurent degree and Frobenius twist that can occur in each Bockstein entry.

\begin{proposition}\label{prop:r5gap}
For any integral lift of a local-local fivefold BT$_1$ with $r=5$,
\[
 \rk B_1\in\{1,2,3,5\}.
\]
In particular, ranks zero and four are impossible.
\end{proposition}
\begin{proof}
For each of the sixteen circular-word types, an entry of $B_1$ has coefficient $\pm1$ in a Laurent degree outside the support of every perturbation. Appendix~\ref{app:r5} lists such a protected degree in each case; hence the rank is nonzero. A nonzero Laurent polynomial is invertible in the residue Ore division ring; no claim of invertibility in the Laurent polynomial ring is needed.

For nine variable types, the full support has a unique perfect matching. Its five matched entries contain only the control coefficients listed in Table~\ref{tab:r5controls}. Every control occurs in every matched entry, in distinct Laurent degrees and with coefficients $\pm1$. If any control is nonzero, all five entries are nonzero. A bipartite support with a unique perfect matching can be triangularized by row and column permutations, so the rank is five. If all controls vanish, the remaining support has maximum matching number three; equivalently, it has a row-column vertex cover of size three, giving rank at most three over any division ring. For the other seven types, every matched entry contains a protected unit coefficient, so the rank is always five. This exhausts all sixteen types.
\end{proof}

\begin{table}[ht]\centering\small
\caption{Variable rank-five types and their controls. Indices are zero-based.}\label{tab:r5controls}
\begin{tabular}{@{}l l l@{}}\toprule
Module words&Left controls $x_{ij}$&Matching columns\\\midrule
$\word{FV}\oplus\word{FFFFVVVV}$&$x_{26}$&$1,0,4,3,2$\\
$\word{FFV}\oplus\word{FFFVVVV}$&$x_{36}$&$2,1,0,4,3$\\
$\word{FVV}\oplus\word{FFFFVVV}$&$x_{37}$&$1,2,0,4,3$\\
$\word{FFFFVFVVVV}$&$x_{04},x_{06}$&$4,3,2,1,0$\\
$\word{FFFFVVFVVV}$&$x_{04}$&$4,3,0,2,1$\\
$\word{FFFFVVVFVV}$&$x_{04}$&$4,3,1,0,2$\\
$\word{FFFFVVVVFV}$&$x_{04},x_{84}$&$4,2,1,0,3$\\
$\word{FFFVFFVVVV}$&$x_{06}$&$4,2,1,0,3$\\
$\word{FFFVVVVFFV}$&$x_{73}$&$2,1,0,4,3$\\\bottomrule
\end{tabular}
\end{table}

For $D=7,r=5$, the only partitions are $[1^3,2^2]$ and $[1^4,3]$, and the latter, with its four length-one factors, is excluded. In the supersingular case $D=10,r=5$, one has $a\ge2$ and hence $e\le3$; partition arithmetic and Proposition~\ref{prop:r5gap} then leave precisely $[1,2^3,3]$ and $[1^2,2,3^2]$. The remaining ambiguity, for $D=8,r=5$, requires Newton constraints, to which we now turn.

\section{Weighted Newton constraints for the two-fifths polygon}\label{sec:two-fifths}
Newton polygons constrain more than the dimension $D$. After a suitable weighting, positive slopes make the reduction of $F$ or $V$ nilpotent, so no cycle in its residue graph may return with a nonzero scalar coefficient; each potential return becomes a vanishing relation among the parameters. This section puts that principle to work.

\subsection{The weighted residue-operator principle}
Adjoin $q$ with $q^d=p$, extend $\sigma(q)=q$, and use the lattice basis $q^{-h_i}e_i$. In $F/q^t$ or $V/q^t$, an entry from $j$ to $i$ of $p$-valuation $m$ has $q$-valuation
\begin{equation}\label{eq:weight}
 dm-t+h_i-h_j.
\end{equation}
The edges are generated explicitly as follows. In the right convention $F=P(I+pX)D_0\sigma$, the parameter $x_{ab}$ gives an $F$ edge $b\to\pi(a)$ of $p$-valuation $1+\eps_b$, and a $V$ edge $\pi(b)\to a$ with coefficient $-\sigma^{-1}(x_{ab})$ and valuation $2-\eps_a$. In the left convention $F=(I+pY)PD_0\sigma$, the corresponding edges for $y_{ab}$ are
\[
 \pi^{-1}(b)\longrightarrow a\quad(F),\qquad
 b\longrightarrow\pi^{-1}(a)\quad(V),
\]
with valuations $1+\eps_{\pi^{-1}(b)}$ and $2-\eps_{\pi^{-1}(a)}$, respectively; the $V$ coefficient is again $-\sigma^{-1}(y_{ab})$. These formulas follow by expanding the exact inverse defining $V$. Higher Witt and inverse-series corrections have at least one additional factor of $p$.

If all values \eqref{eq:weight} are nonnegative, the weighted lattice is stable. If, moreover, all Newton slopes of the operator are positive, its reduction modulo $q$ must be nilpotent, by topological nilpotence in the slope classification; this holds for $\sigma$- and $\sigma^{-1}$-semilinear operators alike. A cycle in the residue graph that returns with a nonzero scalar coefficient is therefore impossible, and each potential return imposes a vanishing relation. The weights below give strictly positive valuation to all higher Witt corrections, so the argument is genuinely semilinear, not a test on constant coefficients.

\subsection{The two linear controls at rank five}
Use the left normal form $F=(I+pY)PD_0\sigma$ and put $y_{ij}=\overline{Y_{ij}}$. When $D=8$, five length-one factors are impossible, so all controls in Table~\ref{tab:r5controls} vanish. For seven of the remaining variable types, take $q^3=p$ and test $F/q,V/q$ with the following weights. Positions follow the concatenated words.
\begin{center}\small
\begin{tabular}{@{}c p{.28\textwidth} p{.28\textwidth} p{.29\textwidth}@{}}
\toprule
No.&$F$ weights&$V$ weights&Vanishing pair $(f_0,v_0)$\\\midrule
1&$2,4,0,1,2,3,4,4,4,2$&$2,3,0,2,3,3,4,3,2,1$&$(\sigma y_{25}+y_{36},\ \sigma^{-1}y_{27}+y_{96})$\\
2&$0,1,2,3,4,3,4,4,4,2$&$0,2,3,3,4,3,4,3,2,1$&$(\sigma y_{03}+y_{14},\ \sigma^{-1}y_{07}+y_{96})$\\
3&$0,1,2,3,4,4,2,4,4,2$&$0,2,3,3,3,2,1,3,2,1$&$(\sigma y_{03}+y_{14},\ y_{07})$\\
4&$0,1,2,3,4,4,4,2,4,2$&$0,2,3,3,3,2,1,0,2,1$&$(\sigma y_{03}+y_{14},\ y_{74})$\\
5&$0,1,2,3,4,4,4,3,1,2$&$1,3,3,3,4,3,2,1,0,2$&$(\sigma y_{03}+y_{14},\ \sigma y_{74}+y_{85})$\\
6&$0,1,2,3,1,2,3,3,3,2$&$0,2,3,3,2,3,4,3,2,1$&$(y_{03},\ \sigma^{-1}y_{07}+y_{96})$\\
7&$0,1,2,3,3,3,2,0,1,2$&$2,3,3,4,3,2,1,0,2,3$&$(y_{03},\ \sigma y_{63}+y_{74})$\\\bottomrule
\end{tabular}
\end{center}
Here type 1 is $\word{FV}\oplus\word{FFFFVVVV}$; types 2--7 are respectively
$\word{FFFFVFVVVV}$, $\word{FFFFVVFVVV}$, $\word{FFFFVVVFVV}$, $\word{FFFFVVVVFV}$, $\word{FFFVFFVVVV}$, and $\word{FFFVVVVFFV}$. All weights lie between zero and four, so every $p^2$ correction has valuation at least $6-1-4=1$.

In each case the residue graph has a single strongly connected block that can carry a cycle; everything else is a nilpotent tail. Two shapes occur. A three-cycle whose last coefficient is $x$ forces $x=0$. Otherwise the block has the shape
\[
 T(a)=b,\quad T(b)=c,\quad T(c)=d+xa,\quad T(d)=yb.
\]
If $T$ is $\phi$-semilinear, then $T^3(b)=(y+\phi(x))b$, and nilpotence forces $y+\phi(x)=0$. Substituting the edge coefficients yields the relations $f_0=v_0=0$ recorded in the table. For example, type 2 gives $\sigma(y_{03})+y_{14}=0$ from $F$ and $\sigma^{-1}(y_{07})+y_{96}=0$ from $V$. Substituting these relations into the exact support in~\eqref{eq:universalB} leaves matching number at most two, hence $\rk B_1\le2$.

The two remaining variable types are excluded outright. For $\word{FFV}\oplus\word{FFFVVVV}$, the $F$ weights
$(1,2,3,0,1,2,3,3,3,2)$ leave the unit three-cycle $0\to1\to2\to0$, which no choice of parameters can alter; for $\word{FVV}\oplus\word{FFFFVVV}$, the $V$ weights
$(1,3,2,0,2,3,3,3,2,1)$ leave $0\to2\to1\to0$. Either cycle contradicts the fact that all slopes of both $F$ and $V$ are strictly greater than $1/3$.

Finally, five positive integers with sum eight include at least two ones. Since $\rk B_1\le2$, there are exactly two, and the other three parts are twos. Thus the partition is $[1^2,2^3]$.

\subsection{The rank-six constraint}
Use the right normal form $F=P(I+pX)D_0\sigma$. The two rank-six types admit the following $q^3=p$ weights:
\[
\begin{array}{c|l|l}
&F/q&V/q\\\hline
\word{FFFVV}\oplus\word{FFVVV}
 &(0,1,2,3,1,0,1,2,0,0)&(0,0,0,2,1,0,1,3,2,1)\\
\word{FFFVFVVVFV}
 &(0,1,2,3,1,2,0,0,0,1)&(0,0,0,2,1,3,2,1,0,1)
\end{array}
\]
In the first row, the only possible cycle-closing coefficients are $a=x_{42}$ and $-\sigma^{-1}(b)$ with $b=x_{96}$; in the second, they are $a=x_{92}$ and $-\sigma^{-1}(b)$ with $b=x_{74}$. Nilpotence forces $a=b=0$ in both cases. For the first type, row and column 1 of $B_1$ always vanish, and row and column 2 now also vanish. For the second, row 1 and column 0 always vanish, and row 2 and column 1 now also vanish. Hence $\rk B_1\le4$. Since $D=8,r=6$ forces at least four length-one factors, the partition is exactly $[1^4,2^2]$.

\section{Supersingular fivefolds of ranks six and seven}\label{sec:ss-ranks}
\subsection{At least three length-one factors at rank six}
For $\word{FFFVFVVVFV}$, the submatrix of $B_1$ in rows $0,3,4$ and columns $2,3,5$ is
\[
 \begin{pmatrix}-z^{-3}&-z&0\\ C&-z^{-1}&-z^3\\z&0&-z^{-1}\end{pmatrix},
 \quad C=(\sigma x_{02}+\sigma^2x_{91})z+(\sigma x_{64}+x_{75})z^{-1}.
\]
If it kills $(u,v,w)^t$, its first and last equations give $v=-z^{-4}u$ and $w=z^2u$. The middle equation becomes $(C+z^{-5}-z^5)u=0$. The protected terms of extreme degree cannot cancel, so this submatrix is invertible.

For $\word{FFFVV}\oplus\word{FFVVV}$, the submatrix in rows and columns $0,3,4$ is
\[
\begin{pmatrix}
a-z&\sigma^{-1}(u)z^{-3}&-u\\
vz^{-1}&C&z^3-z^{-2}\\
-v&z-z^{-4}&\sigma^{-1}(a)z^{-2}+b
\end{pmatrix},
\]
where $u=x_{46},v=x_{92}$ and $C$ has only degrees $-1,1$. Multiply the rows on the left by $z^{-1},z^{-3},z^{-1}$, respectively. The leading matrix at infinity is
$\left(\begin{smallmatrix}-1&0&0\\0&0&1\\0&1&0\end{smallmatrix}\right)$,
which is invertible in every characteristic. The original matrix is therefore invertible over the Ore division ring. Thus both rank-six types satisfy $\rk B_1\ge3$.

For the type with $a=3$, exponent three is possible only with envelope dimensions $(s_0,s_1,s_2)=(2,3,5)$. The kernel of $\U_M\to\U_S$ is killed by $p^2$, while the image has dimension at most $\dim\bigwedge^2k^2=1$. Thus $\dim p^2\U_M\le1$. The candidates with $D=10,r=6,e\le3$ are
\[
 [1^2,2^4],\qquad[1^3,2^2,3],\qquad[1^4,3^2].
\]
The first has too few length-one factors for the Bockstein bound, and the third violates $\dim p^2\U_M\le1$.

\subsection[Semilinear elimination for the rank-six type with a=2]{Semilinear elimination for the rank-six type with $a=2$}
For $\word{FFFVV}\oplus\word{FFVVV}$, the preceding Newton argument gives $a=b=0$. Take $q^5=p$ and weights
\[
 (0,2,4,6,3,1,3,5,2,1),\qquad\Phi=F/q^2.
\]
The lattice is $\Phi$-stable. The unit edges of the residue graph are
$0\to1\to2\to3\to4\to0$ and $5\to6\to7\to8$.
The additional edges are $2\to5$ with coefficient $v$, $2\to9$, and $6\to0$ with coefficient $u$. The space $\Span(e_7,e_8,e_9)$ is a stable nilpotent tail. In the quotient,
\[
 \Phi^5(e_0)=(1+u\sigma^2(v))e_0.
\]
Since the supersingular slopes after normalization are $1/2-2/5>0$, nilpotence forces
\begin{equation}\label{eq:uv}u\sigma^2(v)=-1.\end{equation}
The active four-by-four block of $B_1$ is
\[
\begin{pmatrix}
-z&\sigma^{-1}(u)z^{-3}&-u&0\\
vz^{-1}&C&z^3-z^{-2}&\sigma^2(u)z^2\\
-v&z-z^{-4}&0&-\sigma^{-1}(u)z^{-2}\\
0&v&-\sigma^{-1}(v)z^{-2}&z^{-3}
\end{pmatrix}.
\]
It has the nonzero right kernel vector
$(-\sigma^{-1}(u)z^{-1},0,1,\sigma^2(v)z)^t$.
Only the second row requires comment; its value is
\[
 [1+\sigma^2(u)\sigma^4(v)]z^3-[1+v\sigma^{-2}(u)]z^{-2}=0,
\]
by two Frobenius translates of~\eqref{eq:uv}. Thus the rank is exactly three, and once again the partition is $[1^3,2^2,3]$.

\subsection[The three rank-seven types with a=2]{The three rank-seven types with $a=2$}
These are
$\word{FFVV}\oplus\word{FFFVVV}$,
$\word{FFFVVFFVVV}$, and $\word{FFFVVVFFVV}$.
For the first, put $a=x_{96},u=x_{36},v=x_{91}$. With $q^3=p$, the $F/q$ weights
$(0,1,2,0,0,1,2,3,1,0)$ leave only the cycle-closing coefficient $a$, so $a=0$.
Next take $q^5=p$, $F/q^2$, and weights $(1,3,5,2,0,2,4,6,3,1)$. Modulo the stable nilpotent tail $\Span(e_2,e_3,e_7,e_8,e_9)$, the fifth return coefficient is $v\sigma^2(u)$, giving $u=0$ or $v=0$.
If $a=u=0$, rows $0,2,3,5$ are supported only in columns $0,3$, row 1 vanishes, and only rows 4 and 6 can contribute further. If $a=v=0$, rows $2,3,6$ are supported only in columns $3,6$, rows 1 and 5 vanish, and only rows 0 and 4 can contribute further. Both cases give $\rk B_1\le4$.

For the second type, the $q^3=p$ weights for $F,V$ are
\[
 (0,1,2,3,1,0,1,2,0,0),\qquad(0,0,0,2,1,0,1,3,2,1).
\]
The unique cycles force $x_{92}=x_{96}=0$. Rows 0 and 1 then vanish, rows $2,3,5$ are supported only in columns $3,6$, and only rows 4 and 6 remain; hence the rank is at most four.
For the third type, the weights
\[
 (0,1,2,3,1,0,0,1,2,0),\qquad(0,0,1,3,2,1,0,0,2,1)
\]
force $x_{92}=x_{52}=0$. Row 0 vanishes, rows $1,2,4,5$ are supported only in columns $5,6$, and only rows 3 and 6 remain. Again $\rk B_1\le4$.
The conditions $D=10,r=7,e\le3$ leave $[1^4,2^3]$ and $[1^5,2,3]$; the latter has five length-one factors and is therefore excluded.

\section[Supersingular fivefold envelopes with a-number at least three]{Supersingular fivefold envelopes with $a$-number at least three}\label{sec:ss-envelopes}
When the $a$-number is large, the module lies close to its superspecial envelope and the exponent stays low. The single exception is pinned down completely: its $p$-torsion is one specific circular word.
\begin{proposition}\label{prop:a3}
For a supersingular fivefold with $a\ge3$, either $p^2\U_A=0$, or $a=3$ and
$M/pM$ is the circular-word module $\word{FFFVFVVVFV}$, in which case $r=6$.
\end{proposition}
\begin{proof}
If $a\ge4$, the envelope has depth $n\le1$, and \eqref{eq:kernel} gives the conclusion.
For $a=3$, we have $n\le2$; the cases $n\le1$, $s_0=1$, and $s_1=4$ are already covered by~\eqref{eq:kernel} and Lemma~\ref{lem:envelope}.
Thus only $(s_0,s_1,s_2)=(2,3,5)$ remains.
In this case $pS\subset M$. Let $H$ be the two-dimensional projection of $M/pS$ onto $E_0$,
let $K=(M\cap FS)/pS\subset D_0$, of dimension three, and put $\tau=\sigma^2$.
Stability and minimality of the envelope give
\[
 K=\sigma(H)+\sigma^{-1}(H),\quad\dim(H+\tau H)=3,
\]
and the $\tau$-stable envelope of $H$ is all of $k^5$.
Set $I=H\cap\tau H$, a line.

Suppose first that $\tau I=I$, and choose a Frobenius-rational Witt lift $I_W$.
Since $\sigma(I)\subset K$ and $pS\subset M$, the corresponding pure $f$-lattice is contained in $M$.
The $T=p^{-1}\bigwedge^2F$-stable lattice
\[
 L_3=p^3\bigwedge^2E_0\oplus p^2(E_0\wedge D_0)\oplus p^2\bigwedge^2D_0
\]
is contained in $\bigwedge^2M$.
Adjoin $p^2(I_W\wedge E_0)$ and $p(\sigma(I_W)\wedge D_0)$.
The operator $T$ interchanges these two summands, yielding a full lattice $L\subset\bigwedge^2M$ on which $T$ is bijective.
Modulo $L_3$, only the leading term $p^2\bigwedge^2H$ of $p^2\bigwedge^2M$ remains.
Since $\bigwedge^2H\subset I\wedge E_0$, we obtain $p^2\bigwedge^2M\subset L$.
Lang surjectivity on $L$ now gives $p^2\U_M=0$.

Assume henceforth that $\tau I\ne I$. Choose a generator $v$ of $\tau^{-1}I$; then
$H=\Span(v,\tau v)$.
Minimality of the $\tau$-stable envelope implies that any five consecutive iterates $\tau^iv$ are linearly independent:
a first linear relation of smaller length would generate a proper $\tau$-stable subspace.
Choose a Witt lift and put $e_i=\sigma^{2i}(v),f_i=\sigma(e_i)$ for $i\in\mathbf Z$.
Any five consecutive $e_i$, and likewise any five consecutive $f_i$, form an integral basis, and the following identities hold exactly:
\[
 Fe_i=f_i,\quad Ve_i=f_{i-1},\quad Ff_i=pe_{i+1},\quad Vf_i=pe_i.
\]
Modulo $p$, we have $H=\Span(e_0,e_1)$ and $K=\Span(f_{-1},f_0,f_1)$.
Choose lifts $x,z$ in $M$ of $e_1,e_0$, respectively, allowing arbitrary $f$-components in their graph representatives, and put $y=pe_3$.
In $M/pM$, write
\[
 P=F^3x=pf_2,\quad Q=V^3z=pf_{-2},\quad R=Fy=pf_3,\qquad Vy=P.
\]
Both $(P,Q)$ and $(P,R)$ are bases of $pD_0/(pD_0\cap pM)$, so
$Q=\alpha P+\beta R$ with $\beta\ne0$.
Moreover, $F^3z=V^3x=0$ and $F^4=V^4=0$.

The hypothesis $a=3$ enters here, to control the graph components.
Put $N=(F,V)M$. Since $F^2S\subset M$, we have $F^3S\subset N$.
The length of $M/F^3S$ is $s_0+s_1+s_2=10$.
The image of $N$ in the first layer $D_0$ is the three-dimensional space $K$; write $t_1$ for its dimension in the next layer $pE_0$.
Then $a=10-(3+t_1)=7-t_1$, whence $t_1=4$.
On the other hand, $F(K)+V(K)$ already contributes
$\Span(e_{-1},e_0,e_1,e_2)$, which has dimension four.
Both $Fz$ and $Vx$ have leading term $f_0$, so $Fz-Vx\in N\cap pS$.
Using $pz=px=0$, its $e_0,e_1$ terms can be replaced by graph components; its $e_{-1},e_2$ terms are represented by
$V^2z,F^2x$, respectively, and its remaining $f$-terms lie in $\Span(P,Q)$.
Thus
\[
 Fz-Vx\in\Span(F^2x,V^2z,P,Q).
\]
Furthermore, $x,z,y$ give a basis of $M/(FM+VM)$: the leading $e_3$ term of $y$ lies outside the four-dimensional space above.

Choose $b\ne0$ satisfying $b^{p^{10}-1}=\beta^{p^3}$.
Put $a_0=b^{p^2},\ell=b^{p^6}$, and choose $m$ so that $m^p=b^{p^{-3}}\alpha$.
Make the replacements
\[
 x\leftarrow a_0x,\qquad z\leftarrow bz,\qquad
 y\leftarrow\ell y+mF^2x_{\rm old}.
\]
A direct calculation gives $Vy=F^3x,Fy=V^3z$.
Since $b^p=a_0^{p^{-1}}$, the leading terms of $Fz,Vx$ still agree.
Next choose $u,v,w,t\in k$ and simultaneously replace
\[
 z\leftarrow z+uFx+vF^2x,\qquad
 x\leftarrow x+wVz+tV^2z
\]
using the vectors before replacement on the right-hand sides.
The change in $Fz-Vx$ is
$u^pF^2x+v^pF^3x-w^{p^{-1}}V^2z-t^{p^{-1}}V^3z$.
Since Frobenius is bijective, the coefficients can be chosen to make the new difference vanish.
These replacements preserve $F^3x,V^3z$ and the basis formed by the generators modulo $(F,V)M$.
We therefore obtain the three exact relations
\[
 F^3x=Vy,\qquad Fy=V^3z,\qquad Fz=Vx.
\]
These are precisely the relations of $\word{FFFVFVVVFV}$, whose sources occupy positions $0,4,8$ in the word.
The corresponding ten-dimensional circular-word module surjects onto $M/pM$; equality of dimensions makes this an isomorphism.
Explicitly, a circular-word basis is $(x,Fx,F^2x,P,y,Q,V^2z,Vz,z,Fz)$.
Equation~\eqref{eq:rankrule} gives $r=6$, proving the proposition.
\end{proof}

Proposition~\ref{prop:a3} immediately handles every type with $r=7,a\ge3$: the exponent is at most two,
so the partition must be $[1^4,2^3]$.
For $r=8$, Oort's theorem has already excluded the minimal slope-$2/5$ pair among the two BT$_1$ types.
The remaining word has $a=3$, and the proposition again bounds the exponent by two, forcing $[1^6,2^2]$.
For $r=9,10$, the equality $D=10$ alone forces $[1^8,2]$ and $[1^{10}]$, respectively.
One might hope for the cleaner bound $e\le g-a$, but it fails:
the supersingular monomial lift of $\word{FFFVFVVVFV}$ has $a=3,e=3$ and is already a counterexample.

\section{Exhaustiveness and realization}\label{sec:realization}
\subsection{Exhaustiveness in dimension five by Newton stratum}
In the slope-$1/5$ stratum, $D=4,r\ge4$ determines the partition uniquely.
In the slope-$1/4$ plus slope-$1/2$ stratum, $D=5,r\ge4$ gives the two partitions in the table;
the type with $r=4$ outside the $a=1$ case is the minimal slope-$1/5$ pair and hence does not belong to this stratum.
In the mixed slope-$1/3$ stratum, the cyclic calculation handles $r=4$, Proposition~\ref{prop:r5gap} handles $r=5$,
and the total dimension determines the cases $r=6,7$.
In the slope-$2/5$ stratum, the cyclic calculation handles $r=4$, the weighted Newton constraints handle $r=5,6$,
and the total dimension determines $r=7,8$.
In the supersingular stratum, minimality and Theorem~\ref{thm:staircase} handle $r=4$; the rank gap handles $r=5$;
the protected submatrix of order three and semilinear elimination handle $r=6$; the envelope argument and Newton constraints above handle $r=7,8$;
and the total dimension determines $r=9,10$. Since the enumeration of the seventy types shows that no other value of $r$ occurs, the exhaustion is complete.

Thus, in dimension five, the Newton polygon and $r$ determine the partition, with a single exception: in the supersingular case $r=5$,
the first Bockstein, of rank $1$ or $2$, distinguishes
$[1,2^3,3]$ from $[1^2,2,3^2]$.
Only the Nygaard pencil of a normalized display modulo $p^2$ is needed for this;
we make no claim of an abstract BT$_2$-invariance theorem, and whether a statement of that kind holds in general is a question we leave open.

\subsection{Realizing integral lattices by abelian varieties}
Every symmetric Newton polygon satisfying the denominator-multiplicity condition is realized by an abelian variety; see \cite[\S\S~5.1--5.4, especially \S~5.3]{OortNP}.
Choose such a realization $A_0$, and identify the rational Dieudonn\'e module of $G_0=A_0[p^\infty]$ with the isocrystal containing the target integral $F,V$-stable lattice $M$.
After replacing $M$ by an isomorphic lattice obtained by scaling by a power of $p$, we may assume
\[
 p^N H^1_{\cris}(A_0/W)\subset M\subset H^1_{\cris}(A_0/W)
\]
for some $N$.
By contravariant Dieudonn\'e theory, this inclusion corresponds to a $p$-power isogeny $G_0\to G$ whose finite kernel $H$ lies in $A_0[p^N]$ and whose target has Dieudonn\'e module $M$.
The quotient $A_0/H$ then realizes $M$.
No principal polarization is imposed on the target lattice.
In the supersingular case one may simply start from the $g$th power of a supersingular elliptic curve.

Let $O$ be an ordinary elliptic curve, let $E$ be a supersingular elliptic curve,
and let $C_h$ realize the supersingular cyclic lattice associated with $F^hV^h$ (one may use the relation $F^h-V^h$).
The Newton slopes of each monomial model are the proportions of $V$ in its words.
For monomial models, the Smith calculation is a finite computation with integers. On an exterior successor orbit put $t_i=\eps_a+\eps_b-1$. The diagonal entry of its cycle pencil has $p$-valuation $\max(-t_i,0)$, and the successor entry has valuation $\max(t_i,0)$. The minimum weight of a matching of size $j$ is the least valuation of a $j$-minor. A proper component is a path with at most one perfect matching; a full cycle has two matchings, contributing different Laurent degrees. Thus their lowest-order terms, of coefficient $\pm1$, cannot cancel in any characteristic. Successive differences of the minimum matching weights are the Smith exponents. These matrices have Frobenius-fixed coefficients, so ordinary minors are legitimate here. This proves that the following monomial computations are uniform in the prime.

\Needspace{10\baselineskip}
\subsection{Realizations in dimension four}
\begingroup\small\renewcommand{\arraystretch}{1.06}
\begin{longtable}{@{}l p{.69\textwidth}@{}}\toprule
Partition&Model\\\midrule\endhead
$[]$&$O^4$, or $O^3\times E$\\
$[1]$&$O^2\times E^2$\\
$[1^2]$&$O$ times a minimal slope-$1/3$ threefold\\
$[1^3]$&$O\times E^3$; alternatively, a minimal slope-$1/4$ fourfold\\
$[1,2]$&$O\times C_3$\\
$[1^4]$&A minimal slope-$1/3$ threefold times $E$\\
$[1^2,2]$&The cyclic relation $F^4+pF+pV+V^4$\\
$[1^6]$&$E^4$\\
$[1^4,2]$&$C_2\times C_2$\\
$[1^2,2^2]$&$C_3\times E$\\
$[1,2,3]$&$C_4$\\\bottomrule
\end{longtable}
\endgroup
The mixed cyclic relation defines an integral Dieudonn\'e lattice: in its cyclic basis, the coefficient matrix has the form $U\diag(I_4,pI_4)$, and the special column of $U$ retains its unique unit pivot. Hence $U$ is invertible, while $V=pF^{-1}$ is integral. The same unit-endpoint construction applies to the cyclic models below.
The Newton vertices of the mixed cyclic relation are
\[(-4,0),(-1,1),(1,2),(4,4),\]
so its slopes are $(1/3)^3,(1/2)^2,(2/3)^3$.
The equalities $a=1,r=3,D=4$ uniquely determine $[1^2,2]$.
The two supersingular products have circular words $(\word{FFVV})^2$ and
$\word{FV}\oplus\word{FFFVVV}$, with $r=5,4$, respectively; the exponent bound determines their partitions.

\subsection{Nonsupersingular realizations in dimension five}
The 11 partitions with $f>0$ are obtained by multiplying the corresponding four-dimensional realizations by $O$.
For $f=0$, the all-length-one rows have the following explicit minimal monomial models. Formula~\eqref{eq:rankrule} gives the displayed values of $r$:
\[
\begin{array}{c|l|c|l}
 D&\text{Module words}&r&\text{Partition}\\\hline
 4&\word{FFFFV}\oplus\word{FVVVV}&4&[1^4]\\
 5&\word{FV}\oplus\word{FFFV}\oplus\word{FVVV}&5&[1^5]\\
 7&(\word{FV})^2\oplus\word{FFV}\oplus\word{FVV}&7&[1^7]\\
 8&\word{FFVFV}\oplus\word{FVFVV}&8&[1^8]
\end{array}
\]
Their slopes are obtained directly from the proportions of $V$ in the summands, and $D=r$ forces the indicated partitions.
Every row with $r=4$ is realized by an $a=1$ cyclic relation:
\[
\begin{array}{c|l}
D&\text{Relation}\\\hline
4&F^5+p+V^5\\
5&F^5+pF+pV+V^5\\
7&F^5+pF^2+pV^2+V^5\\
8&F^5+p^2+V^5
\end{array}
\]
The cyclic Newton rule of~\cite{LNV} gives the required polygons directly.
The remaining models are as follows:
\begin{longtable}{@{}c c l p{.46\textwidth}@{}}\toprule
$D$&$r$&Partition&Model\\\midrule\endhead
7&5&$[1^3,2^2]$&The four-dimensional model with relation $F^4+pF+pV+V^4$, multiplied by $E$\\
7&6&$[1^5,2]$&$N\oplus N^\vee$, where $N$ has cyclic relation $F^3+p+V^2$\\
8&5&$[1^2,2^3]$&Replace the $F$-matrix $G_0$ of the word $\word{FFFFVFVVVV}$ by $(I+pE_{0,5})G_0$\\
8&6&$[1^4,2^2]$&$\word{FFFVV}\oplus\word{FFVVV}$\\
8&7&$[1^6,2]$&$\word{FFVFV}\oplus\word{FFVVV}$\\
8&8&$[1^8]$&$\word{FFVFV}\oplus\word{FVFVV}$\\\bottomrule
\end{longtable}
For the model with $D=7,r=5$, adjoining $\word{FV}$ to the cyclic fourfold BT$_1$ gives $\word{FV}\oplus\word{FFFFVVVV}$, whose rank is five by~\eqref{eq:rankrule}; the direct sum has $D=7$ by its Newton polygon.
For $D=7,r=6$, the slopes of $N$ are $(1/3)^3,(1/2)^2$, as follows from the cyclic relation $F^3+p+V^2$. Combining them with the complementary slopes of $N^\vee$ gives $(1/3)^3,(1/2)^4,(2/3)^3$.
Its circular word modulo $p$ is $\word{FFFVV}\oplus\word{FFVVV}$, so $r=6$.
Its Newton polygon differs from that of the monomial lift of the same BT$_1$.
The model with $D=8,r=5$ has Frobenius-fixed coefficients and ordinary characteristic polynomial
$t^{10}-p^2t^5-p^5$, giving Newton slopes $(2/5)^5,(3/5)^5$.
Its BT$_1$ is unchanged and $r=5$. Together with the exclusions proved above, these models determine the listed partitions.

\subsection{The eight supersingular realizations in dimension five}
\begin{longtable}{@{}l c l@{}}\toprule
Module word or product&$r$&Partition\\\midrule\endhead
$\word{FFFFFVVVVV}$&4&$[1,2,3,4]$\\
$\word{FV}\oplus\word{FFFFVVVV}$&5&$[1,2^3,3]$\\
$\word{FFFFVFVVVV}$&5&$[1^2,2,3^2]$\\
$\word{FFFVFVVVFV}$&6&$[1^3,2^2,3]$\\
$(\word{FV})^2\oplus\word{FFFVVV}$&7&$[1^4,2^3]$\\
$\word{FFVFFVVFVV}$&8&$[1^6,2^2]$\\
$\word{FV}\oplus(\word{FFVV})^2$&9&$[1^8,2]$\\
$(\word{FV})^5$&10&$[1^{10}]$\\\bottomrule
\end{longtable}
Every word is balanced, so its monomial lift is supersingular.
For the two rows with $r=5$, direct orbitwise Smith calculations give 1 and 2 factors of length one, respectively.
In every other row, $D$, $r$, and the preceding results determine the partition uniquely.
This establishes existence, in every characteristic, for Theorem~\ref{thm:classification}.

\paragraph{Coda.}
Seen together, the two theorems tell a single story. In the supersingular stratum of dimension five the total dimension is always $D=10$, and as $r$ grows from $4$ to $10$ the staircase $[1,2,3,4]$ of Theorem~\ref{thm:staircase} is gradually flattened into $[1^{10}]$: the factors grow more numerous and shorter, while the envelope bounds of Section~\ref{sec:envelopes} and Proposition~\ref{prop:a3} keep the tallest step in check. Across dimensions four and five, remarkably little of the crystal is needed to fix the shape of $\U_A$: the Newton polygon and $A[p]$, supplemented in a single case by one Bockstein. It would be interesting to know how much more must be read in higher dimension.

\appendix
\section{Enumeration algorithm for circular words}\label{app:bt1}
Tables~\ref{tab:bt1-fourfold} and~\ref{tab:bt1-fivefold} in Subsections~\ref{subsec:bt1-fourfold} and~\ref{subsec:bt1-fivefold} give the complete lists. Their enumeration uses only the circular-word classification and \eqref{eq:rankrule}.
For total height $2g$, first enumerate the integer partitions of $2g$ into parts of size at least two.
For each part size, enumerate the primitive binary necklaces containing both $F,V$, then form multisets whose total counts of $F,V$ are both $g$.
The algorithm is explicit, finite, and exhaustive; note that a circular word may occur more than once as a direct summand.
The values $(a,r)$ apply to every lift of the corresponding BT$_1$; the Newton polygon of its monomial lift is not asserted to be an invariant of arbitrary lifts.

\Needspace{10\baselineskip}
\section{Protected terms at rank five and reproducibility data}\label{app:r5}
The coordinates in the table use zero-based indexing of the kernel bases. At each listed protected degree, at least one coefficient is $\pm1$,
and no first-order integral perturbation contributes in that degree. Different normalizations of the kernel bases may shift the Laurent degrees,
but do not change the rank conclusions.
\begin{longtable}{@{}p{.49\textwidth} c l l@{}}
\toprule Module words&Entry&\shortstack[l]{Perturbation\\degrees}&\shortstack[l]{Protected\\degrees}\\\midrule\endhead
$\word{FV}\oplus\word{FFFV}\oplus\word{FVVV}$&$(0,0)$&$\varnothing$&$1$\\
$\word{FV}\oplus\word{FFFFVVVV}$&$(4,4)$&$-2,0$&$-5,3$\\
$\word{FFV}\oplus\word{FFV}\oplus\word{FVVV}$&$(0,0)$&$\varnothing$&$1$\\
$\word{FFV}\oplus\word{FFFVVVV}$&$(1,2)$&$-1$&$2$\\
$\word{FVV}\oplus\word{FVV}\oplus\word{FFFV}$&$(0,0)$&$\varnothing$&$-1$\\
$\word{FVV}\oplus\word{FFFFVVV}$&$(1,1)$&$0$&$-3$\\
$\word{FFFV}\oplus\word{FFVVVV}$&$(0,3)$&$-3$&$1$\\
$\word{FFFV}\oplus\word{FVFVVV}$&$(0,3)$&$\varnothing$&$1$\\
$\word{FVVV}\oplus\word{FFFFVV}$&$(0,2)$&$1$&$-3$\\
$\word{FVVV}\oplus\word{FFFVFV}$&$(0,3)$&$\varnothing$&$-3$\\
$\word{FFFFVFVVVV}$&$(0,3)$&$\varnothing$&$-4,1$\\
$\word{FFFFVVFVVV}$&$(2,3)$&$\varnothing$&$-3,2$\\
$\word{FFFFVVVFVV}$&$(3,3)$&$\varnothing$&$-2,3$\\
$\word{FFFFVVVVFV}$&$(2,4)$&$-3,-1$&$-7,3$\\
$\word{FFFVFFVVVV}$&$(4,2)$&$\varnothing$&$-4,1$\\
$\word{FFFVVVVFFV}$&$(2,4)$&$\varnothing$&$-2,3$\\
\bottomrule
\end{longtable}

The accompanying computational data retain all twisted terms. A term is recorded as
$(i,j,t,d,c)$, representing $c\sigma^t(x_{ij})z^d$.
Addition combines terms only when their tuples $(i,j,t,d)$ coincide exactly; no substitution $\sigma(x)=x$ is made.
The calculations may be reproduced in the following order:
\begin{enumerate}
\item Generate $\pi,\eps$ and the exterior-square orbits from the circular words, and verify the lists of 20 and 70 types and their values of $r$.
\item Use the graph relations $\pm z^a x_i=\pm z^b x_j$ to compute integral Laurent bases of the left and right kernels,
and verify $L\mathcal A_0=0=\mathcal A_0R$ by direct substitution.
\item Generate all first-order terms using the common-index rule for $X^{[2]}$, and expand according to
$z^uxz^v=\sigma^u(x)z^{u+v}$ to obtain the full Bockstein.
\item Check over the integers the protected terms, the unique perfect matchings, and the matching numbers of the support after imposing the required vanishing conditions.
\item Apply \eqref{eq:weight} entry by entry to verify the integrality of the weighted lattices and the strictly positive valuations of higher-order terms,
and list all edges of valuation zero and all strongly connected components.
\end{enumerate}
The data make available all inputs and outputs of these finite calculations.
The conclusions for arbitrary characteristic and arbitrary Witt coefficients rest on the normalization, semilinear, and valuation arguments in the main text,
rather than on extrapolation from finite-field samples.

\section{Reproducibility and scope of the computations}\label{app:reproducibility}
The supplementary programs operate on integer Laurent monomials, circular words, and explicitly recorded Frobenius-twisted coefficients. They check the complete BT$_1$ lists, the protected Bockstein entries, the matching arguments, and the weighted residue graphs. In particular, the calculation is not restricted to matrices whose coefficients are fixed by Frobenius. A monomial $c\sigma^t(x_{ij})z^d$ retains its twist index $t$ throughout.

The independent graph verifier uses its own normalized kernel bases, related to the row-echelon convention in the text by permutations and multiplication of individual basis vectors by signed Laurent monomials. These changes preserve all ranks and support-matching conclusions; the comparison is checked directly in the rank-six and rank-seven verification programs. For a deterministic construction of the graph bases, propagate the relations $x_j=\pm z^e x_i$ along the graph of the two-term residue equations. A forced zero kills its connected component; a cycle with nonzero total Laurent degree also kills it, since $z^m\pm1$ is nonzero. In each remaining component, assign $1$ to its least-index coordinate and propagate the other entries. Apply the same procedure to the transpose to obtain the left kernel. Direct multiplication verifies both kernel identities over $\mathbf Z[z,z^{-1}]$. The derivative rule in~\eqref{eq:universalB} then gives every first-order coefficient with its Frobenius twist. Unique matchings may be tested by deleting each matched edge in turn; a second perfect matching would contradict uniqueness. After controls vanish, a maximum matching or a minimum vertex cover gives the stated rank bounds without a noncommutative determinant.

The finite checks can be reproduced by running the supplied Python programs in the order
\begin{enumerate}
\item \texttt{scripts/verify\_bt1.py} and \texttt{scripts/verify\_fivefold\_tables.py};
\item \texttt{scripts/verify\_r5\_rank\_gap.py} and \texttt{scripts/verify\_r5\_weights.py};
\item \texttt{scripts/verify\_r6\_bockstein.py} and \texttt{scripts/verify\_r6\_weights.py};
\item \texttt{scripts/verify\_r7\_bockstein.py} and \texttt{scripts/verify\_r7\_weights.py}.
\end{enumerate}
The accompanying JSON records expose the finite inputs and outputs. The arbitrary-dimensional staircase argument does not depend on these finite calculations. Its orbit matching, exact weight balance, and inverse-path identities are proved in Section~\ref{sec:staircase}. The classification computations likewise supplement, rather than replace, the proofs of lift normalization, Newton nilpotence, and integral lattice realization.

Finally, we record what the arguments avoid. Localization is performed on finite Witt truncations before passing to the isogeny category, and no assertion that an arbitrary primitive operator on the infinite Witt group has finite kernel is used. No ordinary determinant is applied to a noncommutative matrix; ordinary determinants appear only for displayed monomial matrices whose entries lie in a commutative coefficient subring. No odd-characteristic anti-self-dual decomposition is used at $p=2$.

\section*{Disclosure of AI-assisted preparation}
During the preparation of this manuscript, ChatGPT and Codex were used to assist with drafting, computational exploration, and checking, and Claude was used for language editing. AI tools are not listed as authors. Responsibility for the mathematical content, citations, and final manuscript rests with the author.

\end{document}